\documentclass{amsart}

\usepackage{amsmath, bm, amssymb, amsthm}
\usepackage{mathtools}
\usepackage{verbatim}
\usepackage{graphicx}
\usepackage{amsbsy}
\usepackage{array}
\usepackage{graphpap, color, paralist, pstricks}
\usepackage[mathscr]{eucal}
\usepackage[pdftex,colorlinks,backref=page,citecolor=blue]{hyperref}
\usepackage{cleveref}
\usepackage[numbers]{natbib}

\newtheorem{theorem}{Theorem}[section]
\newtheorem{corollary}[theorem]{Corollary}
\newtheorem{lemma}[theorem]{Lemma}
\newtheorem{proposition}[theorem]{Proposition}
\newtheorem{remark}[theorem]{Remark}
\newtheorem{assumption}[theorem]{Assumption}

\newtheorem{definition}{Definition}[section]

\newcounter{bullet}

\usepackage{setspace}
\setdisplayskipstretch{1}

\usepackage{geometry}
\usepackage{comment}
\newcommand*\diff{\mathop{}\!\mathrm{d}}
\DeclareMathOperator{\Leb}{Leb}
\DeclareMathOperator{\Haus}{Haus}
\DeclareMathOperator{\Jac}{Jac}
\DeclareMathOperator*{\argmin}{arg\,min}

\begin{document}

\title{Solving the marginal-constrained stochastic inverse problem via optimal transport}

\author{Samopriya Basu}
\address{Independent researcher}
\email{basusamapriya@gmail.com}

\author{Jakwang Kim}
\address{School of Data Science, The Chinese University of Hong Kong, Shenzhen}
\email{jakwangkim@cuhk.edu.cn}

\begin{abstract}
In this paper we study the stochastic inverse problem with a marginal
constraint. Given a measure $P$ on $\mathbb{U}\times\mathbb{V}$ and its
pushforward $P_{\mathbb{X}} = g_{\#}P$ on $\mathbb{X}$, we assume that the
$\mathbb{V}$-marginal of $P$ is a prescribed measure $P_{\mathbb{V}}$. The
\emph{Uniform Ansatz}---the maximum-entropy measure obtained by disintegrating
the uniform measure on each fibre $g^{-1}\{x\}$ with respect to
$P_{\mathbb{X}}$---need not satisfy this additional marginal constraint.

To resolve this, we propose three ways of selecting a measure for the
constrained stochastic inverse problem that is closest to the Uniform Ansatz,
based respectively on the $f$-divergence, optimal transport and weak optimal
transport. Minimizing these functionals over the set of probability measures
satisfying the pushforward and marginal constraints---that is, solving the
corresponding projection problems---yields a solution of the inverse problem.
Under suitable conditions we prove existence, uniqueness and characterization
of the solutions to the three problems. Using $\Gamma$-convergence, we further
show that the solution maps are stable in the weak topology: for any convergent
sequence of input data, the associated solutions admit a subsequence converging
to a solution of the problem corresponding to the limiting data. In particular,
the optimal transport and weak optimal transport projections are computable via
multimarginal optimal transport and shadow projection, respectively. As a
byproduct of the proofs, we establish the existence of a disintegration family
of $P_{\mathbb{V}}$ with respect to $P_{\mathbb{X}}$ by a multifunction
argument, which is a new result in this literature.
\end{abstract}


\maketitle

\section{Introduction}\label{sec: Introduction}

Inverse problems are ubiquitous in modern science and engineering. Together with
forward problems they constitute the two main categories of problems arising from
the scientific modeling of natural phenomena. Broadly construed, the
\emph{forward problem} maps model inputs to observations, so that specifying the
inputs determines the observations. The corresponding \emph{inverse problem}
reverses this process and seeks the inputs that produced the observations.
Schematically, the model defines a \emph{forward map}
$g\colon\Theta\to\mathbb{X}$ which, for an input $\theta\in\Theta$, returns
the observation $g(\theta)\in\mathbb{X}$. The inverse problem is then to
determine an input $\theta\in\Theta$ consistent with an observation
$x\in\mathbb{X}$, that is, such that
\[
  \theta\in g^{-1}\{x\} := \{\vartheta\in\Theta \colon g(\vartheta)=x\}.
\]
While $g$ is a function---fixed inputs produce a unique output---it is not
assumed to be injective, and in most applications of interest it is not.

A class of inverse problems that has attracted sustained attention is that of the
so-called \emph{stochastic inverse problems}. Here we assume an underlying but
unknown probability measure $P$ on the measurable space
$(\Theta,\mathcal{B}(\Theta))$. Through the forward map $g$, $P$ is pushed
forward to a distribution $P_{\mathbb{X}}$ on
$(\mathbb{X},\mathcal{B}(\mathbb{X}))$, which is observed---either modeled
parametrically or, more practically, defined empirically from observations
$x_1,\dots,x_N\in\mathbb{X}$. That is, $P$ and $P_{\mathbb{X}}$ are related by
$P_{\mathbb{X}} = g_{\#}P = P\circ g^{-1}$, i.e., for every
$D\in\mathcal{B}(\mathbb{X})$,
\begin{equation}\label{eq:pushforward}
  P_{\mathbb{X}}(D) = P\{\theta\in\Theta \colon g(\theta)\in D\}.
\end{equation}
The corresponding inverse problem is then to construct, from $g$ and the
\emph{data distribution} $P_{\mathbb{X}}$, a probability measure $\hat{P}$ that
can serve as a surrogate for $P$ in the sense that it too is pushed forward to
$P_{\mathbb{X}}$ by $g$, i.e., $\hat{P}\circ g^{-1} = P_{\mathbb{X}}$. No
information about the original $P$ is available beyond the fact that it pushes
forward to $P_{\mathbb{X}}$, and nothing in the pair $(P_{\mathbb{X}},g)$
distinguishes $\hat{P}$ from $P$; this is therefore the best one can hope for.

So far we have only assumed that $\Theta$ and $\mathbb{X}$ are topological
spaces, so that Borel $\sigma$-algebras can be defined on them; in fact we
restrict attention to (measurable) subsets of Euclidean spaces. We also require
that $P_{\mathbb{X}}$ assign no mass outside the range of $g$, i.e.,
$P_{\mathbb{X}}(\mathbb{X}\smallsetminus g[\Theta])=0$. These and further
assumptions are made precise in \Cref{section: Preliminaries}, where the problem
is introduced formally; for now, both the input space $\Theta$ and the output
space $\mathbb{X}$ are taken as known. Recall that $P$ \emph{disintegrates}
along $g$ as
\begin{equation}\label{eq:disint_basic}
  P = \int_{\mathbb{X}}P_{g^{-1}\{x\}}(\cdot)\,P_{\mathbb{X}}(\diff x),
\end{equation}
where, for each $x\in\mathbb{X}$, $P_{g^{-1}\{x\}}$ is a probability measure on
$(\Theta,\mathcal{B}(\Theta))$ concentrated on the fiber $g^{-1}\{x\}$.
Conversely, for any feasible choice of probabilities
$\{\hat{P}_{g^{-1}\{x\}}\}_{x\in\mathbb{X}}$ on the fibers, the construction
\eqref{eq:disint_basic} can be read backwards to produce a solution of the
inverse problem, an observation made in \citet{breidt2011} and the starting point
of the measure-theoretic approach to stochastic inversion. Each such choice is
called an \emph{Ansatz}; different Ansätze give different solutions, but all of
them are pushed forward by $g$ to $P_{\mathbb{X}}$. Identifying the ``true''
Ansatz $\{P_{g^{-1}\{x\}}\}_{x\in\mathbb{X}}$ would recover the actual underlying
distribution $P$, which is impossible without prior knowledge of $P$.

The choice of Ansatz is the crux of the problem, and the literature on
stochastic inversion can be read as a sequence of answers to how that choice
should be made. The method of \citet{breidt2011} provides a detailed algorithm, approximating level sets of the forward map by piecewise-linear contours and assigning probabilities through ratios of volumes in the induced
contour regions, with the Ansatz fixed implicitly by a volume convention along
each contour. \citet{Butler2012} supply convergence together with a posteriori
error estimates that separate finite-sampling error in the output distribution
from numerical error in the forward map, and \citet{butler2014} extend the methodology to the multivariate setting, and isolate what the
data actually determine, namely the probabilities of contour events. Yang \cite{yang2018} reformulates the problem slightly, and initiates an infinite-dimensional extension.
%but not the distribution of mass within a single level set. 

A complementary line of work states the selection principle variationally on the space of measures itself: \citet{li2026inverseproblemsprobabilitymeasure} show that entropy selects a density constant on each level set whereas second-moment minimization
concentrates mass at minimum-norm points, and that when exact fits are infeasible
a $\phi$-divergence returns the observed law conditioned on the range of the
forward map while a $p$-Wasserstein distance returns its projection onto that
range. Finally, \citet{li2026stochasticinverseproblemstability} show that the
geometry measuring the mismatch governs both the conditioning of the inversion
--- Wasserstein bounds reflect that of the forward map, whereas $f$-divergences
are invariant under bijective transformations of the observation --- and its
regularization, relative-entropy and Wasserstein analogues of Tikhonov
regularization requiring parameters tuned to the size of the data perturbation,
with conditions available for exponential convergence of the associated
Wasserstein gradient flows.

%And the word \emph{marginal} appears only on the data side, where it refers to the law of the observation or to its projection onto the range of $g$.
Two features are common to these formulations. The only requirement placed on a
candidate measure is the pushforward constraint \eqref{eq:pushforward}. Nothing is assumed known of the input. In many applications, however, the input is not a black box: part of it may be measured directly, so that its law is known independently of the observation. Suppose then that $\Theta$ factors as the product $\mathbb{U}\times\mathbb{V}$ and that the marginal distribution $P_{\mathbb{V}} := P(\mathbb{U}\times\cdot)$ of $P$ on $(\mathbb{V},\mathcal{B}(\mathbb{V}))$ is known, possibly empirically. It follows immediately from \eqref{eq:disint_basic} that, for
$B\in\mathcal{B}(\mathbb{V})$, 
\begin{equation}\label{eq:disint_marg}
  P_{\mathbb{V}}(B) = P(\mathbb{U}\times B)
  = \int_{\mathbb{X}}P_{g^{-1}\{x\}}(\mathbb{U}\times B)\,P_{\mathbb{X}}(\diff x),
\end{equation}
so that any Ansatz $\{\hat{P}_{g^{-1}\{x\}}\}_{x\in\mathbb{X}}$ must satisfy
\eqref{eq:disint_marg} when substituted into the disintegration formula, if the
reconstructed $\hat{P}$ is to respect the constraint on its marginal. This is a
constraint on the input that the observation does not encode, and no Ansatz
chosen by convention can be expected to meet it.

In this paper we solve this \emph{margin-constrained stochastic inverse problem}
and study the stability of its solutions. Our proposal is to start from an
arbitrary initial Ansatz and transport it, in an appropriate sense, to an Ansatz
that satisfies the marginal constraint, which can then be used to solve the
constrained stochastic inverse problem. Our approach here differs substantially from the only other solution proposed to this problem known to us in \cite{prasadan2026}, where under some assumption on the dimensions of the output and input spaces, the problem was reframed as an uncontrained stochastic inverse problem with an unknown coupling on the augmented output space.

\subsection{Problem setting}\label{subsec: setting}

Let $\mathbb{U}\subset\mathbb{R}^{s}$ and $\mathbb{V}\subset\mathbb{R}^{t}$ be
compact sets, and let $\mathbb{O}\subseteq\mathbb{R}^{s+t}$ be an open set
containing $\mathbb{U}\times\mathbb{V}$. Suppose that
$\bar{g}\colon\mathbb{O}\longrightarrow\mathbb{R}^{k}$ is smooth, that
$g = \bar{g}|_{\mathbb{U}\times\mathbb{V}}$, and that
$\mathbb{X} = g(\mathbb{U}\times\mathbb{V})$, which is a compact subset of
$\mathbb{R}^{k}$. Assume that $\mathrm{rank}(Dg) = k$ on
$\mathbb{U}\times\mathbb{V}$, and that
$\mathbb{U}\times\mathbb{V} = \bar{g}^{-1}(\mathbb{X})$. These conditions imply
that, for every $x\in\mathbb{X}$, the inverse set
$g^{-1}\{x\} :=\{(u,v)\in\mathbb{U}\times\mathbb{V} : g(u,v) = x\}$ is a
nonempty, compact, smooth embedded manifold without boundary, of dimension
$s+t-k$.

Let $P$ be an unknown probability measure on $\mathbb{U}\times\mathbb{V}$, and let
$P_{\mathbb{X}} := g_\#(P)$ be its pushforward by $g$ on $\mathbb{X}$. The
disintegration of $P$ along $g$ with respect to $P_{\mathbb{X}}$ is given by
\begin{equation}\label{eq:disint}
  P(E) = \int_{\mathbb{X}}P_x(E)\,P_{\mathbb{X}}(\diff x),
  \qquad E\in\mathcal{B}(\mathbb{U})\otimes\mathcal{B}(\mathbb{V}),
\end{equation}
where each $P_x$ is a probability measure supported on $g^{-1}\{x\}$, and the
disintegrating collection is unique up to $P_{\mathbb{X}}$-almost everywhere
equivalence. The problem of estimating this unknown $P$ from $g$ and
$P_{\mathbb{X}}$ is the inverse problem considered here.

It is ill-posed in the sense that it may admit multiple solutions. Among them,
the simplest choice of disintegrating measures is
$P_x(\cdot)\propto\Haus_{\mathbb{R}^{s+t}}^{s+t-k}(\cdot\cap g^{-1}\{x\})$ for
each $x\in\mathbb{X}$. We call this the \emph{Uniform Ansatz}, since it
distributes mass evenly over each contour $g^{-1}\{x\}$:
\begin{equation*}\label{eq:unifAns}
  \mathrm{Unif}_x(\cdot) :=
  \frac{\Haus_{\mathbb{R}^{s+t}}^{s+t-k}\bigl(\cdot\cap g^{-1}\{x\}\bigr)}
       {\Haus_{\mathbb{R}^{s+t}}^{s+t-k}\bigl(g^{-1}\{x\}\bigr)}.
\end{equation*}
Since $g^{-1}\{x\}$ is a smooth manifold of dimension $s+t-k$ for every $x$,
$\mathrm{Unif}_x(\cdot)$ is well defined for every $x$. The integral
\begin{equation*}\label{eq:unifDisint}
  Q(\diff u,\diff v) := \int_{\mathbb{X}}\mathrm{Unif}_x(\diff u,\diff v)\,
  P_{\mathbb{X}}(\diff x)
\end{equation*}
defines a probability measure on $\mathbb{U}\times\mathbb{V}$. We say that a
probability measure $\rho$ on $\mathbb{U}\times\mathbb{V}$ satisfies the
\emph{pushforward constraint} if
\begin{equation}\label{eq: pushforward constraint}
  g_\#(\rho) = P_{\mathbb{X}}.
\end{equation}
It is an immediate consequence of the construction that $Q$ satisfies the
pushforward constraint, and \citet{chi2021} showed that $Q$ indeed maximizes
entropy among all probability measures satisfying
\eqref{eq: pushforward constraint}.

Here we consider the problem with an additional constraint, a \emph{marginal
constraint}: a probability measure $\rho$ must satisfy not only
\eqref{eq: pushforward constraint} but also the $\mathbb{V}$-marginal constraint
\begin{equation}\label{eq: marginal constraint}
  \rho_{\mathbb{V}}(\cdot) := \rho(\mathbb{U}\times\cdot) = P_{\mathbb{V}}(\cdot).
\end{equation}
In general $Q$ need not satisfy \eqref{eq: marginal constraint}. The problem of
interest in the present paper is to find a reasonable candidate satisfying both
\eqref{eq: pushforward constraint} and \eqref{eq: marginal constraint} under
general conditions. Equivalently, we ask:
\begin{quote}
\itshape Which probability measure is closest to the maximum-entropy one, in an
appropriate sense, among those satisfying both the pushforward constraint
\eqref{eq: pushforward constraint} and the marginal constraint
\eqref{eq: marginal constraint}?
\end{quote}

\subsection{Contributions}

\begin{itemize}
  \item We propose \emph{projection} problems over the set of probability
    measures, which select a measure closest to the maximum-entropy one in an
    appropriate sense while satisfying both the pushforward constraint and the
    marginal constraint: the projections are taken in \emph{$f$-divergence},
    \emph{optimal transport} and \emph{weak optimal transport}; see
    \Cref{def: f-divergence projection}, \Cref{def: optimal transport projection} and
    \Cref{def: Bayes optimal transport minimization}.
  \item We establish both existence and uniqueness of the solution of each
    problem, and characterize it under mild conditions; see
    \Cref{Theorem: solution for KL projeciton},
    \Cref{Theorem: solution for OT projection} and
    \Cref{Theorem: solution for Bayes projections}.
  \item We provide an equivalent \emph{multimarginal optimal transport}
    formulation of the optimal transport projection, which allows one to solve
    the problem in practice; see \Cref{prop:multi-marginal OT}.
  \item We prove that the solutions of the three problems are
    \emph{consistent} under weak convergence of sample-based estimators to the
    population data, the argument being based on the \emph{$\Gamma$-convergence}
    framework; see \Cref{Theorem: consistency of $f$-divergence} and
    \Cref{Theorem: consistency of optimal transport projection}.
  \item As a byproduct, we obtain a new result on the existence of a    disintegration family for multifunctions; see \Cref{Theorem:mult_dis}.
\end{itemize}

\subsection{Organization}

\Cref{section: Preliminaries} introduces the preliminaries used in the paper.
\Cref{section: main results} proposes the main optimization problems of interest
and analyzes them. The stability of the solutions in the weak topology, which
yields consistency, is discussed in \Cref{sec: consistency}. The equivalent
multimarginal optimal transport formulation of the optimal transport projection
is presented in \Cref{sec: multimarginal}. Several deferred proofs are collected
in \Cref{sec: deferred proofs}, and \Cref{sec: conclusion} summarizes the paper
and discusses future work.

\section{Preliminaries}\label{section: Preliminaries}

Optimal transport (OT) is our main tool in this paper. For the reader's
convenience we give a brief primer on it, concentrating on the topics that enter
the proofs below. The optimal mass transfer problem was first studied by
\citet{monge1781memoire} in the eighteenth century, though his progress was only
preliminary. More than a century and a half later it was taken up again by
\citet{kantorovich1942translocation, kantorovich1948problem}, who recast it as a
linear program and thereby created the modern framework for the problem, work
that was among the contributions recognized by his 1975 Nobel Memorial Prize in
Economic Sciences. Since then OT has developed deep connections with PDEs,
geometry and probability
\cite{Brenier91, mccann1994convexity, Caffarelli_contraction, Benamou_brener2000,
Otto2000GeneralizationOA, otto2001geometry, Lott2004RicciCF, Figalli2010Invent,
Kim2010JEMS, Figall2011duke, Caffarelli2013Reine, Figalli2015CMP,
GOZLAN20173327}, and it plays an increasingly central role in applications
ranging from finance and statistics to machine learning: model-free methods in
mathematical finance and their statistical inference~\cite{hobson2012robust,
Beiglb_Juillet16, kim2024convexorder}, the mean-field limit of two-layer neural
networks~\cite{mei2018mean, chizat2018global, sirignano2020mean,
Rotskoff2022CPAM}, diffusion generative models~\cite{de2021diffusion,
wang2021deep, hamdouche2023generative}, variational
inference~\cite{lambert2022variational, diao2023forward}, and adversarially
robust training~\cite{pydi2021the, Trillos2020AdversarialCN, jakwang2023JMLR}.

We now introduce OT rigorously. Given Polish probability spaces
$(\mathbb{X},\mu)$ and $(\mathbb{Y},\nu)$ and a \emph{cost function}
$c\colon\mathbb{X}\times\mathbb{Y}\to\mathbb{R}\cup\{-\infty,\infty\}$, the
\emph{Monge problem}, introduced in \cite{monge1781memoire}, is to find a map
$T\colon\mathbb{X}\to\mathbb{Y}$ attaining the infimum in
\[
  \inf_{T:\,T_{\#}\mu=\nu}\ \int_{\mathbb{X}}c\bigl(x,T(x)\bigr)\,\mu(\diff x),
\]
where $T_{\#}\mu$ denotes the pushforward of $\mu$ by $T$, that is,
$(T_{\#}\mu)(B) := \mu\bigl(T^{-1}(B)\bigr)$. A minimizing map need not exist,
even for a fairly regular $c$, because the admissible set
$\{T\colon T_{\#}\mu = \nu\}$ lacks the compactness required for a direct argument.

\citet{kantorovich1942translocation, kantorovich1948problem} enlarged the
admissible class from maps to couplings with marginals $\mu$ and $\nu$, which is
a convex relaxation. The resulting minimization is an infinite-dimensional linear
program---for this reason Kantorovich is regarded as one of the founders of
linear programming---namely
\begin{equation}\label{def: optimal transport}
  C(\mu,\nu) := \inf_{\pi\in\Pi(\mu,\nu)}
  \int_{\mathbb{X}\times\mathbb{Y}}c(x,y)\,\pi(\diff x,\diff y),
\end{equation}
where $\Pi(\mu,\nu)$ is the set of probability measures on
$\mathbb{X}\times\mathbb{Y}$ with marginals $\mu$ and $\nu$. When $\mathbb{X}$
and $\mathbb{Y}$ are Polish, $\Pi(\mu,\nu)$ is nonempty and compact for the weak
topology, and for nonnegative lower semicontinuous $c$ a minimizer of the
Kantorovich problem always exists \cite[Theorem 4.1]{villani2008optimal}.

One of the problems studied below involves \emph{weak optimal transport}, which
was introduced by \citet{GOZLAN20173327} and, independently, by
\citet{Alibert_2019}, and has since been studied intensively
\cite{backhoff2019existence, Gozlan_Juillet20, Alfonsi_2020,
backhoff2022stability, backhoff2022applications, Jourdain_2023,
yh_yl_stochastic_order, chone2024weakoptimaltransportunnormalized}. By the
disintegration theorem every $\pi\in\Pi(\mu,\nu)$ admits a representation
\[
  \pi(\diff x,\diff y) = \pi_x(\diff y)\,\mu(\diff x),
\]
in which $\{\pi_x\}_{x\in\mathbb{X}}$ is a regular conditional kernel, that is,
$\pi_x(\diff y) := \pi(\diff y\mid x)$. For a functional
$C : \mathbb{X}\times\mathcal{P}(\mathbb{Y})\to\mathbb{R}\cup\{\infty\}$, weak
optimal transport is defined by
\[
  \mathrm{WOT}_C(\mu,\nu) := \inf_{\pi\in\Pi(\mu,\nu)}
  \int_{\mathbb{X}}C(x,\pi_x)\,\mu(\diff x).
\]

Finally, given a convex function $f : (0, \infty) \rightarrow \mathbb{R}$ with $f(1) =0$, the $f$-divergence is defined by
\[
  D_f(\mu\,\|\,\nu) =
  \begin{cases}
    \displaystyle\int f \left( \frac{\diff\mu}{\diff\nu} \right) \diff\nu
      & \text{if } \mu\ll\nu,\\[1ex]
    \infty & \text{otherwise}.
  \end{cases}
\]
By choosing $f$ accordingly, the $f$-divergence recovers from the KL-divergence to the total variation distance, $\chi^2$ distance, Squared Hellinger distance, Le Cam distance and so on.

\section{Projection problems}\label{section: main results}

We define the feasible set, the subset of probability measures on
$\mathbb{U}\times\mathbb{V}$ satisfying the marginal and pushforward
constraints, by
\begin{equation}\label{eq: solution space}
  \Pi(P_{\mathbb{V}}, P_{\mathbb{X}}, g)
  := \bigl\{ \rho \in \mathcal{P}(\mathbb{U}\times\mathbb{V}) :
  \rho_{\mathbb{V}} = P_{\mathbb{V}}\ \text{and}\ g_{\#}\rho
  = P_{\mathbb{X}} \bigr\}.
\end{equation}
A central idea of this paper is that of \emph{projection}. For a functional
$\mathcal{L}\colon
\mathcal{P}(\mathbb{U}\times\mathbb{V})\times\mathcal{P}(\mathbb{U}\times\mathbb{V})
\longrightarrow\mathbb{R}\cup\{\infty\}$ we solve the projection problem
\begin{equation}\label{def: projection}
  \inf_{\rho\in\Pi(P_{\mathbb{V}},P_{\mathbb{X}},g)}
  \mathcal{L}(\rho, Q).
\end{equation}
A minimizer $\rho^{\star}$ of \eqref{def: projection} can be understood as the
projection of $Q$ onto the feasible set with respect to the functional
$\mathcal{L}$. In this paper we propose three such functionals: \emph{KL
divergence}, \emph{optimal transport} and \emph{weak optimal transport}.

The first formulation we propose is $f$-divergence projection over the feasible set:
\begin{equation}\label{def: f-divergence projection}
  \inf_{\rho\in\Pi(P_{\mathbb{V}},P_{\mathbb{X}},g)}
  D_f(\rho\,\|\,Q).
\end{equation}
Observe that the infimum in \eqref{def: f-divergence projection} is infinite unless
$P_{\mathbb{V}}$ is absolutely continuous with respect to $Q_{\mathbb{V}}$. Even
under that assumption, it is not immediately obvious that
\eqref{def: f-divergence projection} admits a finite value, since the marginal condition
places no restriction on the $\mathbb{U}$-marginal. The first theorem shows that,
under the assumption of absolute continuity, \eqref{def: f-divergence projection} does
admit a solution.

\begin{theorem}\label{Theorem: solution for KL projeciton}
Assume that $P$ is absolutely continuous and $D_f(P \mid \mid Q) < \infty$. Then \eqref{def: f-divergence projection} is finite, and it has a minimizer $\rho^\star$. In addition, if $f$ is strictly convex, then it has a unique minimizer.

Define
\begin{equation*}
    T: \mathbb{U} \times \mathbb{V} \longrightarrow \mathbb X\times\mathbb V,
    \quad
    T(u,v):=(g(u,v),v),
    \quad
    R:=T_\#Q.
\end{equation*}
Let $\Pi(P_{\mathbb X},P_{\mathbb V})$ denote the set of couplings of $P_{\mathbb X}$ and $P_{\mathbb V}$. Then,
\begin{equation}\label{eq:kl-coupling-reduction}
    \inf_{\rho\in\Pi(P_{\mathbb V},P_{\mathbb X},g)}
    D_f(\rho\mid \mid Q)
    =
    \inf_{\eta\in\Pi(P_{\mathbb X},P_{\mathbb V})}
    D_f(\eta \mid \mid R).
\end{equation}
Moreover, if $\eta^\star$ is a minimizer of the right-hand side of \eqref{eq:kl-coupling-reduction}, then
\begin{equation}\label{eq:kl-optimal-lift}
    \rho^\star(\mathrm du,\diff v)
    :=
    \frac{\mathrm d\eta^\star}{\mathrm dR}
    \left(g(u,v),v\right)\,
    Q(\mathrm du,\diff v)
\end{equation}
is a minimizer for \eqref{def: f-divergence projection}, and $T_\#\rho^\star=\eta^\star$.

Conversely, every finite-entropy minimizer of the left-hand side of \eqref{eq:kl-coupling-reduction} is obtained in this way from a minimizer of the right-hand side of \eqref{eq:kl-coupling-reduction}.
\end{theorem}

\begin{proof}
Since $Q \ll \gg \Leb^{s+t}$ by \Cref{lem: absolutely continuous Q}, by the assumption of $P$, $P \ll Q$ and $D_f(P \mid \mid Q) < \infty$. Since $D_f(\cdot \mid\mid Q )$ is lower semicontinuous and $P \in \Pi(P_{\mathbb{V}}, P_{\mathbb{X}}, g)$ is non-empty and compact thanks to \Cref{prop: weakly compact and convex}, it admits a solution with the finite $f$-divergence. Additionally, if $f$ is strictly convex, so as $D_f(\cdot \mid \mid Q)$, which implies the uniqueness since $\Pi(P_{\mathbb{V}}, P_{\mathbb{X}}, g)$ is convex.

Pick $\rho\in\Pi(P_{\mathbb V},P_{\mathbb X},g)$ and set $\eta:=T_\#\rho$. Then
\[
    \eta_{\mathbb X}=g_\#\rho=P_{\mathbb X},
    \quad
    \eta_{\mathbb V}=\rho_{\mathbb V}=P_{\mathbb V}.
\]
Thus $\eta\in\Pi(P_{\mathbb X},P_{\mathbb V})$.

Let $I$ and $J$ denote the left-hand and right-hand infima in \eqref{eq:kl-coupling-reduction}, respectively. First, we shall show that $I\geq J$. Suppose $D_f(\rho\mid \mid Q)<\infty$. Disintegrating $\rho$ and $Q$ with respect to $T$ gives
\[
    \rho(\diff u, \diff v)
    =
    \int_{\mathbb X\times\mathbb V}
    \rho_{x,v}(\diff u, \diff v)\,\eta(\diff x,\diff v),
    \quad
    Q(\diff u, \diff v)
    =
    \int_{\mathbb X\times\mathbb V}
    Q_{x,v}(\diff u, \diff v)\,R(\diff x,\diff v).
\]
Here $\rho_{x,v}$ and $Q_{x,v}$ are the conditional laws on
$\mathbb{U} \times \mathbb{V}$ given $T(u, v)=(x,v)$. By the chain rule for $f$-divergence (\Cref{lem: chain rule for f-divergence}),
\begin{equation}\label{eq:kl-chain-rule-T}
    D_f(\rho\mid \mid Q)
    =
    D_f(\eta\mid \mid R)
    +
    \int_{\mathbb X\times\mathbb V}
    D_{f_r(x,v)}(\rho_{x,v}\mid \mid Q_{x,v})\,
    \eta(\diff x,\diff v)
\end{equation}
where
\[
    r(x,v) := \frac{\diff \eta(x,v)}{\diff R(x,v)}, \quad f_r(t):=\frac{f(rt)-f(r)}{r}.
\]
Since the integral on the right-hand side of \eqref{eq:kl-chain-rule-T} is nonnegative,
\[
    D_f(\rho\mid \mid Q)
    \geq D_f(T_\#\rho\mid \mid R).
\]
Taking the infimum over $\Pi(P_{\mathbb V},P_{\mathbb X},g)$ gives $I\geq J$.

Let $\eta\in\Pi(P_{\mathbb X},P_{\mathbb V})$ satisfy $D_f(\eta \mid \mid R)<\infty$. Then $\eta \ll R$. Recall a density of $\eta$ with respect to $R$ by
\[ 
    r(x,v) := \frac{\diff \eta(x,v)}{\diff R(x,v)},
\]
and define
\begin{equation}\label{eq:kl-lift-density}
    \rho^\eta(\diff u, \diff v):=r(T(u,v))\,Q(\diff u, \diff v).
\end{equation}
This is a probability measure since
\[
    \int_{\mathbb{U} \times \mathbb{V}} r(T(u,v))\,Q(\diff u, \diff v)
    =
    \int_{\mathbb X\times\mathbb V}
    r(x,v)\,R(\diff x,\diff v)
    =1.
\]

For every Borel set $B\subseteq\mathbb X\times\mathbb V$,
\begin{align*}
    T_\#\rho^\eta(B) =
    \int_{T^{-1}(B)}r(T(u,v))\,Q(\diff u, \diff v) =
    \int_B r(x,v)\,R(\diff x,\diff v)
    =\eta(B),
\end{align*}
which implies $T_\#\rho^\eta=\eta$. Also,
\[
    g_\#\rho^\eta=\eta_{\mathbb X}=P_{\mathbb X},
    \quad
    (\rho^\eta)_{\mathbb V}=\eta_{\mathbb V}=P_{\mathbb V}.
\]
Thus $\rho^\eta\in\Pi(P_{\mathbb V},P_{\mathbb X},g)$.

Furthermore, 
\begin{align}
    D_f(\rho^\eta\mid \mid Q)
    &=
    \int_{\mathbb{U} \times \mathbb{V}} f \left( \frac{\diff \rho^\eta (u,v)}{\diff Q(u,v)} \right) Q(\diff u, \diff v)
    \notag\\
    &=
    \int_{\mathbb{U} \times \mathbb{V}} f \left( r(T(u,v)) \right) Q(\diff u, \diff v)
    \notag\\
    &=
    \int_{\mathbb{X} \times \mathbb{V}} f \left( r(x,v) \right) R(\diff x, \diff v)
    \notag\\
    &=
    D_f(\eta\mid \mid R).
    \label{eq:kl-lift-entropy}
\end{align}
If $J<\infty$, choosing a minimizing sequence of couplings with finite $f$-divergence, \eqref{eq:kl-lift-entropy} then verifies $I\leq J$. If $J= \infty$, $I = J = \infty$ trivially. This shows \eqref{eq:kl-coupling-reduction}.

If $\eta^\star$ minimizes the coupling problem with finite value, then its lift $\rho^{\eta^\star}$ is feasible and
\[
    D_f(\rho^{\eta^\star}\mid \mid Q)
    =
    D_f(\eta^\star\mid \mid R)
    =J=I.
\]
Thus \eqref{eq:kl-optimal-lift} defines a minimizer of the
original problem.

Conversely, suppose that $\rho^\star$ is a finite-entropy minimizer of the original problem, and set $\eta^\star:=T_\#\rho^\star$. Then
\[
    J
    \leq D_f(\eta^\star\mid \mid R)
    \leq D_f(\rho^\star\mid \mid Q)
    =I=J.
\]
Thus $\eta^\star$ minimizes the coupling problem. Equality in \eqref{eq:kl-chain-rule-T} implies
\[
    (\rho^\star)_{x,v}=Q_{x,v} \text{ for }\eta^\star\text{-almost every }(x,v).
\]
Therefore $\rho^\star$ is precisely the reference-conditional lift of $\eta^\star$, as asserted.
\end{proof}

The $f$-divergence projection \eqref{def: f-divergence projection} makes sense only if $P_{\mathbb{V}} \ll Q_\mathbb{V}$. Otherwise, \eqref{def: f-divergence projection} does not give a meaningful framework, therefore, a different minimization problem should be considered to obtain a reasonable practical solution to the margin-constrained stochastic inverse problem.

A second natural formulation is the \emph{optimal transport projection} defined as 
\begin{equation}\label{def: optimal transport projection}
    \inf_{\rho \in \Pi(P_{\mathbb{V}}, P_{\mathbb{X}}, g) } C(\rho, Q).
\end{equation}
In this paper, we assume that a cost function $c$ satisfies general conditions, which includes the $p$-th power of distance for $1 < p < \infty$. Optimal transport with such regular cost functions was pioneered by Gangbo and McCann~\cite{gangbo1996geometry}. Key features of such cost functions are strict convexity, cone geometry, and superlinearity.

\begin{assumption}\label{assumption: strict convexity of cost function}
$c(x,x')=h(x-x')$, where $h:\mathbb{R}^p \longrightarrow [0, \infty)$, $h\in C^1(\mathbb R^p)$ with $h(0)=0$ is a symmetric and continuous function satisfying
\begin{enumerate}
	\item[(A1)] $h$ is strictly convex on $\mathbb{R}^p $,
	\item[(A2)] given a height $r\in \mathbb{R}_+$ and an angle $\theta \in (0,\pi) $, there exists some $M:=M(r, \theta)>0$ such that for all $|p |>M$, one can find a cone 
	\begin{align*}
		K(r, \theta, z,p):=\left\lbrace x\in \mathbb{R}^p  : | x-p|| z|\cos(\theta/2)\leq \left< z,x-p \right>\leq  r| z| \right\rbrace,
	\end{align*}
	with vertex at $p$ on which $h$ attains its maximum at $p$,
	\item[(A3)] $\lim_{|x | \longrightarrow \infty}\frac{h(x)}{|x | }= \infty $.
\end{enumerate}    
\end{assumption}

\begin{theorem}\label{Theorem: solution for OT projection}
Assume that \Cref{assumption: strict convexity of cost function} holds. Then, optimal transport projection problem \eqref{def: optimal transport projection} admits a unique minimizer. Furthermore, a unique minimizer is given by
\[
    \rho^\star=T^\star_\#Q,
\]
where, for $Q$-almost every $(\tilde{u}, \tilde{v})$, 
\begin{equation}\label{eq:general-p-map}
    T^\star(\tilde{u}, \tilde{v}) = (\tilde{u}, \tilde{v})- (\nabla h)^{-1} (
\nabla\phi^\star(\tilde{u}, \tilde{v})).
\end{equation}
Here, $\phi^\star$ is an associated optimal dual potential for the dual of \eqref{def: optimal transport projection}.
\end{theorem}

\begin{proof}
Since $\Pi(P_{\mathbb{V}}, P_{\mathbb{X}}, g)$ is weakly compact and convex proved in \Cref{prop: weakly compact and convex} and $C(\cdot, Q)$ is lower semicontinuous, \eqref{def: optimal transport projection} always has a solution.

Let $\rho^1, \rho^2$ be two optimizers. Since $Q \ll \Leb^{s+t}$ by \Cref{lem: absolutely continuous Q}, by \cite[Theorem 3.7]{gangbo1996geometry}, for each $i=1,2$, there is a unique optimal transport plan $\pi^i$ from $Q$ to $\rho^i$ such that
\[
    \pi^i = (\mathrm{Id}, T^i)_\#(Q).
\]
Since $\Pi(P_{\mathbb{V}}, P_{\mathbb{X}}, g)$ is convex, for any $t \in [0,1]$, $t\rho^1 + (1-t)\rho^2 \in \Pi(P_{\mathbb{V}}, P_{\mathbb{X}}, g)$, and it also achieves the minimum. Since $t \pi^1 + (1-t)\pi^2$ is a feasible coupling between $Q$ and $t\rho^1 + (1-t)\rho^2$, applying \cite[Theorem 3.7]{gangbo1996geometry} for it implies that it should be induced by a transport map, which yields that
\[
    T^1 = T^2.
\]
This proves the uniqueness.

Let $\rho^\star$ be a unique minimizer for \eqref{def: optimal transport projection}. By the standard argument, there is a dual of $C(\rho^\star, Q)$, which is given as
\[
    \sup_{\phi + \psi \leq c} \int \phi(\tilde{u}, \tilde{v}) Q(\diff \tilde{u}, \diff \tilde{v}) + \int \psi(u, v) \rho^\star(\diff u, \diff v).
\]
Since \Cref{assumption: strict convexity of cost function} holds, by \cite[Proposition 3.6]{gangbo1996geometry}, there is a unique transport map $T^\star : \mathbb{U} \times \mathbb{V} \rightarrow \mathbb{U} \times \mathbb{V}$ satisfying \eqref{eq:general-p-map}.
\end{proof}

The stochastic inverse problem admits a \emph{Bayesian interpretation}. Define a pushforward operator $\mathcal{G} : \mathcal{P}(\mathbb{U} \times \mathbb{V}) \longrightarrow \mathcal{P}(\mathbb{U} \times \mathbb{V} \times \mathbb{X})$ by
\begin{equation}\label{eq: pushforward operator}
    \mathcal{G}(\rho) := (\text{Id}, g)_\#(\rho).
\end{equation}
Let
\[
    \mathcal A:=\mathcal G \left(\Pi(P_{\mathbb V},P_{\mathbb X},g) \right),
\]
and, for $\gamma\in\mathcal A$, let $\gamma_x:=\gamma_x$ denote its conditional law on $\mathbb{U} \times \mathbb{V}$.

Every feasible $\rho \in \Pi(P_{\mathbb{V}}, P_{\mathbb{X}}, g)$ defines the joint law
\begin{equation}\label{eq:joint}
 \gamma= \mathcal{G}(\rho) , \quad \gamma(\diff u, \diff v,\diff x) =\rho(\diff u, \diff v)\delta_{x=g(\lambda, v)}(\diff x)
 =P_{\mathbb{X}}(\diff x)\rho_x(\diff u, \diff v).
\end{equation}
Thus $\rho$ can be interpreted as a latent prior, $x=g(u, v)$ as a noiseless observation model, and $\rho_x$ as its posterior. Sampling $X\sim P_{\mathbb{X}}$ and then $(u, v \mid X=x)\sim\rho_x$ uses the reverse factorization of this same joint law. The optimization selects a latent
law, and hence a family of posteriors, satisfying both prescribed marginals. This is related to the distribution-consistent viewpoint in stochastic inverse problems~\cite{Butler2018}.

If $\rho_x=\delta_{T(x)}$ for a measurable $T:\mathbb X \longrightarrow \mathbb{U} \times \mathbb{V}$, then $\rho=\rho_T:=(T)_\#P_{\mathbb{X}}$. Such conditionals are admissible when $g(T(x))=x$ $P_{\mathbb{X}}\text{-a.e.}$ and $\left( (T)_\#P_{\mathbb{X}}\right)_\mathbb{V}=P_{\mathbb{V}}.$ Since $\rho_T$ should be chosen to minimize $\mathcal{L} (\rho_{T}, \mathrm{Unif}_{g^{-1} \{ X \}})$ for each $X$, the projection problem \eqref{def: projection} becomes
\[
    \inf_{ \{\rho_T \}}\mathbb{E}_{X \sim P_{\mathbb{X}}} \mathcal{L} (\rho_{T}, \mathrm{Unif}_{g^{-1} \{ X \}})
\]
This is exactly the Bayes risk of the estimator $T(X)$ under the reference prior $Q$ and loss $c$. Thus the restriction of~\eqref{def: projection} to Dirac conditionals is a \emph{constrained Bayesian estimation problem}.

However, $\{\rho_T\}$ might not be able to satisfy the marginal constraint. To resolve it, extending the above Bayes minimization to randomized Bayesian minimization, we have the following \emph{weak optimal transport projection}:
\begin{align}\label{def: Bayes optimal transport minimization}
    \inf_{\rho \in \Pi(P_{\mathbb{V}}, P_{\mathbb{X}}, g) }  \mathbb{E}_{X \sim P_{\mathbb{X}}} C(\rho_X, \mathrm{Unif}_{X} ).
\end{align}
Note that by the convexity of optimal transport \cite[Theorem 4.8]{villani2008optimal}, it is straight forward that the infimum in \eqref{def: optimal transport projection} does not exceed that in \eqref{def: Bayes optimal transport minimization}.

\begin{remark}
One can also consider
\[
    \inf_{\rho \in \Pi(P_{\mathbb{V}}, P_{\mathbb{X}}, g)}\mathbb{E}_{X \sim P_{\mathbb{X}}}
    D_f(\rho_X\mid \mid \mathrm{Unif}_{X}).
\]
Extend $\rho \in \Pi(P_{\mathbb{V}}, P_{\mathbb{X}}, g)$ and $Q$ naturally on $\mathbb{U} \times \mathbb{V} \to \mathbb{X}$. Then, \Cref{lem: chain rule for f-divergence} implies that, since both $\rho_\mathbb{X}=Q_\mathbb{X}=P_\mathbb{X}$,
\[
    D_f(\rho \mid \mid Q) = \mathbb{E}_{X \sim P_{\mathbb{X}}}
    D_{f_r(X)}(\rho_X\mid \mid \mathrm{Unif}_{X}).
\]
Hence, randomized $f$-divergence projection is equivalent to \eqref{def: f-divergence projection}.
\end{remark}

A next theorem describes existence, uniqueness and characterization of solutions for \eqref{def: Bayes optimal transport minimization}.

\begin{theorem}\label{Theorem: solution for Bayes projections}
Assume that $c$ is lower semicontinuous. Then, there is a solution for \eqref{def: Bayes optimal transport minimization}.

    Assume further that there is a unique disintegration family of $P_{\mathbb{V}}$, $\{ P_{\mathbb{V}}(\cdot \mid x) \}$, along $g$ with respect to $P_{\mathbb{X}}$, and $c$ is separable, i.e.,
    \[
        c( (u_1, v_1), (u_2, v_2)) = c_{\mathbb{U}}(u_1, u_2) + c_\mathbb{V} (v_1, v_2).
    \]
    Let $\pi_x$ denote an optimal coupling achieving $C_\mathbb{V}(P_{\mathbb{V}}(\cdot \mid x), (\mathrm{Unif}_{x})_{\mathbb{V}}(\cdot))$, which is written as 
\[
    \pi_x(\diff v_1, \diff v_2) = \kappa_x(\diff v_2 \mid v_1) (\mathrm{Unif}_{x})_{\mathbb{V}}(\diff v_1).
\]
    Then, for $P_{\mathbb{X}}$-almost every $x$, $\rho^\star_x$ is given as
\begin{equation*}
    \rho^\star_x(\diff u, \diff v)  := \int_\mathbb{V} \kappa_x(\diff v \mid u) \mathrm{Unif}_{x}(\diff u, \diff u).
\end{equation*}
Moreover,
\[
    \eqref{def: Bayes optimal transport minimization} = \mathbb{E}_{X \sim P_{\mathbb{X}} } C_\mathbb{V}(P_{\mathbb{V}}(\cdot \mid X), (\mathrm{Unif}_{x})_{\mathbb{V}}(\cdot)).
\]
\end{theorem}

\begin{remark}[Disintegration family of $P_{\mathbb{V}}$]
By assumption, $P$ has a disintegration family with respect to
$P_{\mathbb{X}}$, unique for $P_{\mathbb{X}}$-almost every $x$. Pushing each
member of the family forward to its $\mathbb{V}$-marginal yields a disintegration
family for $P_{\mathbb{V}}$ with respect to $P_{\mathbb{X}}$; see
\Cref{prop:projection of disintegration}.

Since $P$ is unknown in our setting, it is not a priori obvious that $P_{\mathbb{V}}$ admits such a family: $g$ is defined on $\mathbb{U}\times\mathbb{V}$ rather than on
$\mathbb{V}$, so the disintegration theorem does not apply to $P_{\mathbb{V}}$
directly. One can nevertheless construct from $g$ a multifunction (set-valued
map, or correspondence) from $\mathbb{V}$ to $\mathbb{X}$, and then show that a
disintegration family of $P_{\mathbb{V}}$ with respect to $P_{\mathbb{X}}$ exists.
We emphasize that such a family is generally not unique; see \Cref{Theorem:mult_dis}.
\end{remark}

\begin{proof}
Recalling \eqref{eq: pushforward operator}, since $(\text{Id}, g)$ is continuous, so as $\mathcal{G}$ under weak topology. Since $\Pi(P_{\mathbb{V}}, P_{\mathbb{X}}, g)$ is compact by \Cref{prop: weakly compact and convex}, so as $\mathcal{G}(\Pi(P_{\mathbb{V}}, P_{\mathbb{X}}, g)) \subset \mathcal{P}(\mathbb{U} \times \mathbb{V} \times \mathbb{X})$.

It is not hard to check that
\begin{align}\label{eq: lifting equality}
    \inf_{\rho \in \Pi(P_{\mathbb{V}}, P_{\mathbb{X}}, g) }  \mathbb{E}_{X \sim P_{\mathbb{X}}} C(\rho_X, \mathrm{Unif}_{x}) = \inf_{\gamma \in \mathcal A} \int_{\mathbb{X}} C(\gamma_x( \cdot), \mathrm{Unif}_{x} ) \gamma_\mathbb{X}(\diff x).
\end{align}
If there is a solution $\gamma^\star$ for the right-hand side of \eqref{eq: lifting equality}, then, $\rho^\star$ defined as the $\mathbb{U} \times \mathbb{V}$-marginal of $\gamma^\star$, i.e.,
\[
    \rho^\star (\diff u, \diff v) := \int_\mathbb{X} \gamma^\star(\diff u, \diff v, \diff x),
\]
is a solution $\rho^\star$ for \eqref{def: Bayes optimal transport minimization}. In particular, its disintegration family along $g$ with respect to $P_{\mathbb{X}}$ is given by
\[
    \rho^\star_x := \gamma^\star_x.
\]
Therefore, it suffices to show the existence of solutions of the right-hand sides of \eqref{eq: lifting equality}.

Define a functional
\begin{equation}\label{eq: weak OT functional}
    \mathcal{P}(\mathbb{U} \times \mathbb{V} \times \mathbb{X}) \owns \gamma \longmapsto J(\gamma)  := \int_{\mathbb{X}}  C( \gamma_x, \mathrm{Unif}_{x})   \gamma_{\mathbb{X}}(\diff x). 
\end{equation}
Combining \Cref{lem: l.s.c. of functional} with \cite[Proposition 2.8]{backhoff2019existence} implies that $J(\cdot)$ is lower semicontinuous. Since $\mathcal{A}$ is weakly compact, this completes the claim.

Observe that 
\[
    \inf_{\rho \in \Pi(P_{\mathbb{V}}, P_{\mathbb{X}}, g) } \int_{\mathbb{X}} C(\rho_x, \mathrm{Unif}_{x} ) P_{\mathbb{X}}(\diff x)
    = \inf_{ \{ B_{\mathbb{V}}( \cdot \mid x) \}} \int_{\mathbb{X}} \inf_{(\rho_x)_{\mathbb{V}} = B_{\mathbb{V}}( \cdot \mid x) } C(\rho_x, \mathrm{Unif}_{x} ) P_{\mathbb{X}}(\diff x)
\]
where $\{ B_{\mathbb{V}}( \cdot \mid x) \}$ is a disintegration family of $P_{\mathbb{V}}$ along $g$ with respect to $P_{\mathbb{X}}$ by \Cref{Theorem:mult_dis}. If $\{ P_{\mathbb{V}}(\cdot \mid x) \}$ exists uniquely, we have
\[
    \min_{\rho \in \Pi(P_{\mathbb{V}}, P_{\mathbb{X}}, g) } \int_{\mathbb{X}} C(\rho_x, \mathrm{Unif}_{x} ) P_{\mathbb{X}}(\diff x)
    =  \int_{\mathbb{X}} \inf_{(\rho_x)_\mathbb{V} = P_{\mathbb{V}}(\cdot \mid x) } C(\rho_x, \mathrm{Unif}_{x} ) P_{\mathbb{X}}(\diff x).
\]
Applying \Cref{prop: C_V projection} for the integrand, the conclusion follows.
\end{proof}

\section{Consistency}\label{sec: consistency}
Suppose we observe samples from $P_{\mathbb{X}}$ and $P_{\mathbb{V}}$ are only accessible. Hence, it is natural to consider \emph{sample-based} problems and solutions. Given $n$ samples of $X_i$'s drawn i.i.d. from $P_{\mathbb{X}}$ and $m$- samples of $V_j$'s drawn i.i.d. from $P_{\mathbb{V}}$, let $\hat{P}_{\mathbb{X},n}$ and $\hat{P}_{\mathbb{V},m}$ be any estimators of $P_{\mathbb{X}}$ and $P_{\mathbb{V}}$, respectively, such that as $n,m \rightarrow \infty$,
\[
    \hat{P}_{\mathbb{X},n} \longrightarrow P_{\mathbb{X}}, \quad \hat{P}_{\mathbb{V},m} \longrightarrow P_{\mathbb{V}}
\]
weakly. It is not hard to see that without further assumption, for example if $\hat{P}_{\mathbb{X},n}$ and $\hat{P}_{\mathbb{V},m}$ are empirical measures, $\Pi(\hat{P}_{\mathbb{V},m}, \hat{P}_{\mathbb{X},n}, g)$ might be empty with a postive probability. In order to guarantee that the problem is well posed, we assume the following.

\begin{assumption}\label{assumption: non-emptiness}
$\Pi(\hat{P}_{\mathbb{V},m}, \hat{P}_{\mathbb{X},n}, g) \neq \emptyset$ for all $n,m$ almost surely.
\end{assumption}

In order to prove the consistency of empirical solutions, we need to guarantee that our optimization problems should converge in a certain sense. Here we adapt the \emph{$\Gamma$-convergence} studied in calculus of variation: see \cite{gamma_convergence_for_beginners} and references therein.

\begin{definition}\label{def: gamma-convergence}
Given the sequence of functionals $\{ F_n : \mathcal{X} \rightarrow \mathbb{R}\cup\{\pm \infty\} \}$, the $\Gamma$-lower limit $\Gamma \text{-}\liminf_{n \rightarrow \infty} F_n : \mathcal{X} \rightarrow \mathbb{R}\cup\{\pm \infty\}$ as
\[
    \left( \Gamma \text{-}\liminf_{n \rightarrow \infty} F_n \right) (x) := \inf \left\{ \liminf_{n \rightarrow \infty} F_n (x_n)\colon x_n \rightarrow x \right\},
\]
and the $\Gamma$-upper limit $\Gamma \text{-}\limsup_{n \rightarrow \infty} F_n : \mathcal{X} \rightarrow \mathbb{R}\cup\{\pm \infty\}$ as
\[
    \left( \Gamma \text{-}\limsup_{n \rightarrow \infty} F_n \right) (x) := \inf \left\{ \limsup_{n \rightarrow \infty} F_n (x_n)\colon x_n \rightarrow x \right\},
\]
are defined for every $x \in \mathcal{X}$. The $\Gamma$-limit is $F : \mathcal{X} \rightarrow \mathbb{R}\cup\{\pm \infty\}$ if for any $x \in \mathcal{X}$,
\[
    F(x) := \left(\Gamma \text{-}\lim_{n \rightarrow \infty} F_n \right)(x)= \left( \Gamma \text{-}\liminf_{n \rightarrow \infty} F_n \right) (x) = \left( \Gamma \text{-}\limsup_{n \rightarrow \infty} F_n \right) (x).
\]
\end{definition}

Let $\hat{Q}_n$ denote the uniform ansatz given $\hat{P}_{\mathbb{X}, n}$, i.e.,
\[
    \hat{Q}_n (\cdot):= \int_{\mathbb{X}}\mathrm{Unif}_{x}(\cdot)\hat{P}_{\mathbb{X}, n}(\diff x).
\]
In \Cref{prop: weak convergence of hat Q}, we prove $\hat{Q}_n \rightarrow Q$ weakly as $n \rightarrow \infty$ if $\hat{P}_{\mathbb{X}, n} \rightarrow P_{\mathbb{X}}$ weakly as $n \rightarrow \infty$.

Define a conventional indicator function denoting a hard constraint: given $A \subseteq \mathcal{P}(s)$,
\[
    \iota_{A}(\rho) :=
    \begin{cases}
        0 \quad \text{if $\rho \in A$,}\\
        \infty \quad \text{otherwise}.
    \end{cases}
\]

The following theorem establishes the consistency: as sample-based estimators $\hat{P}_{\mathbb{X},n} \longrightarrow P_{\mathbb{X}}$ and $\hat{P}_{\mathbb{V},m} \longrightarrow P_{\mathbb{V}}$ weakly, solution for each proposed problem converges to a population solution.

\begin{theorem}[Consistency of $f$-divergence projection]\label{Theorem: consistency of $f$-divergence}
Assume that $\hat{P}_{\mathbb{X},n} \longrightarrow P_{\mathbb{X}}$ and $\hat{P}_{\mathbb{V},m} \longrightarrow P_{\mathbb{V}}$ weakly, and \Cref{assumption: non-emptiness} holds. Assume further that for every $\rho\in\Pi(P_{\mathbb{V}},P_{\mathbb{X}},g)$ such that
$D_f(\rho\mid \mid Q)<\infty$, there exist, for all
sufficiently large $n$ and $m$, measures $\rho_{n,m}\in \Pi (\hat{P}_{\mathbb{V},m},\hat{P}_{\mathbb{X},n},g )$ such that $\rho_{n,m}\longrightarrow\rho$ as $n,m\rightarrow\infty$, and
\[
    \limsup_{n,m\rightarrow\infty}
    D_f(\rho_{n,m}\mid \mid \hat{Q}_n)
    \leq
    D_f(\rho\mid \mid Q).
\]
Let $\rho_{n,m}$ be a minimizer of $D_f(\cdot\mid \mid \hat{Q}_n) + \iota_{\Pi(\hat{P}_{\mathbb{V},m}, \hat{P}_{\mathbb{X},n}, g)}(\cdot)$. Then, there is a subsequence of $\{\rho_{n,m}\}$ converging to a minimizer of $D_f(\cdot \mid \mid Q) + \iota_{\Pi(P_{\mathbb{V}}, P_{\mathbb{X}}, g)}(\cdot)$.
\end{theorem}

\begin{proof}
Let $A$ and $B$ be the closures of $\{ P_{\mathbb{V}, m}\}$ and $\{ \hat{P}_{\mathbb{X},n}\}$, respectively, both of which are compact \Cref{lemma: compactness of coupling}. Therefore, combining \Cref{lem: gamma-convergence of f-divergence} with \Cref{lem: gamma-convergence}, the conclusion follows. 
\end{proof}

\begin{theorem}[Consistency of optimal transport and weak optimal transport projections]\label{Theorem: consistency of optimal transport projection}
Assume that $\hat{P}_{\mathbb{X},n} \rightarrow P_{\mathbb{X}}$ and $\hat{P}_{\mathbb{V},m} \rightarrow P_{\mathbb{V}}$ weakly, and \Cref{assumption: strict convexity of cost function} and \Cref{assumption: non-emptiness} hold.    
\begin{enumerate}
    \item[(i)] Assume further that for every $\rho\in\Pi(P_{\mathbb{V}},P_{\mathbb{X}},g)$ such that $C(\rho, Q) < \infty$, there exist, for all sufficiently large $n$ and $m$, measures $\rho_{n,m}\in \Pi (\hat{P}_{\mathbb{V},m},\hat{P}_{\mathbb{X},n},g )$ such that $\rho_{n,m}\longrightarrow\rho$ weakly as $n,m\rightarrow\infty$ and
\[
    \liminf_{n,m \rightarrow \infty} C(\rho_{n,m}, \hat{Q}_n) < \infty.
\]
Let $\rho_{n,m}\in \Pi (\hat{P}_{\mathbb{V},m},\hat{P}_{\mathbb{X},n},g )$ be a minimizer of $C(\cdot, \hat{Q}_n)$. Then, there is a subsequence of $\{\rho_{n,m}\}$ converging to $\rho\in\Pi(P_{\mathbb{V}},P_{\mathbb{X}},g)$ which a minimizer of $C(\cdot, Q)$. 
    \item[(ii)] Assume further that for every $\rho\in\Pi(P_{\mathbb{V}},P_{\mathbb{X}},g)$ such that $\mathbb{E}_{X \sim P_{\mathbb{X}}} C(\rho_X, \mathrm{Unif}_{x}) < \infty$, there exist, for all sufficiently large $n$ and $m$, measures $\rho_{n,m}\in \Pi (\hat{P}_{\mathbb{V},m},\hat{P}_{\mathbb{X},n},g )$ such that $\rho_{n,m}\longrightarrow\rho$ as $n,m\rightarrow\infty$, and
    \[
    \limsup_{n,m\rightarrow\infty}
    \mathbb{E}_{X \sim P_{\mathbb{X}, n}} C(\rho_X, \mathrm{Unif}_{x})
    \leq
    \mathbb{E}_{X \sim P_{\mathbb{X}}} C(\rho_X, \mathrm{Unif}_{x}).
    \]
    
    Let $\rho_{n,m} \in \Pi (\hat{P}_{\mathbb{V},m},\hat{P}_{\mathbb{X},n},g )$ be a minimizer of $\mathbb{E}_{X \sim \hat{P}_{\mathbb{X},n}} C(\rho_X, \mathrm{Unif}_{x})$. Then, there is a subsequence of $\{\rho_{n,m}\}$ converging to $\rho\in\Pi(P_{\mathbb{V}},P_{\mathbb{X}},g)$ which a minimizer of $\mathbb{E}_{X \sim P_{\mathbb{X}}} C(\rho_X, \mathrm{Unif}_{x})$. 
\end{enumerate}
\end{theorem}

\begin{proof}
(i) Recall that $A$ and $B$ are the closures of $\{ P_{\mathbb{V}, m}\}$ and $\{ \hat{P}_{\mathbb{X},n}\}$, respectively, both of which are compact \Cref{lemma: compactness of coupling}. Therefore, combining \Cref{lem: gamma-convergence of optimal transport} with \Cref{lem: gamma-convergence}, it follows.

(ii) Recalling \eqref{eq: pushforward operator}, let
\[
    \mathcal{A}_{n,m} := \mathcal{G} ( \Pi(\hat{P}_{\mathbb{V},m}, \hat{P}_{\mathbb{X},n},g) ), \quad \mathcal{A} := \mathcal{G} ( \Pi(P_{\mathbb{V}},P_{\mathbb{X}},g)  ).
\]
Using \eqref{eq: lifting equality}, it suffices to prove the following: if $\gamma_{n,m} \in \mathcal{A}_{n,m}$ is a minimizer for $J(\gamma) + \iota_{\mathcal{A}_{n,m}}$, then there is a convergent subsequence of $\{\gamma_{n,m}\}$ to a minimizer of $J(\gamma) + \iota_{\mathcal{A}}$. Define
\[
    \mathcal{S}:= \text{cl} \left( \left( \bigcup \mathcal{A}_{n,m} \right) \cup \mathcal{A} \right). 
\]
Since $\mathbb{U} \times \mathbb{V} \times \mathbb{X}$ is compact, $\mathcal{S} \subseteq \mathcal{P}(\mathbb{U} \times \mathbb{V} \times \mathbb{X})$ is weakly compact. Then, as similar to the proof of (i), combining \Cref{lem: gamma convergence of localized} with \Cref{lem: gamma-convergence}, it follows.
\end{proof}

\begin{remark}[$\Gamma$-convergence of $f$-divergence]
In \cite[Proposition 3.2]{Mariani_Gammaconvergence_LDP18}, the $\Gamma$-convergence of KL-divergence is proved. To the best of our knowledge, the $\Gamma$-convergence of unconstrained $f$-divergence is not yet proven in the literature. We provide the $\Gamma$-convergence of $f$-divergence in \Cref{prop: gamma_convergence of f-divergence} as a byproduct of this paper. AI tools (ChatGPT 6.2) were used to draft parts of the proofs.    
\end{remark}

\begin{remark}[The additional recovery assumption is essential]
\Cref{prop: gamma_convergence of f-divergence} describes that as $\hat{Q}_n \rightarrow Q$ weakly, $D_f(\cdot \mid \mid \hat{Q}_n) \rightarrow D_f(\cdot \mid \mid Q)$ in $\Gamma$-convergence sense. But this unconstrained result does not ensure that its recovery sequences in \Cref{lem: gamma convergence lemma}(ii)  belong to the constraint set $\mathcal{A}_{n,m}$. The additional recovery assumption should be imposed for the chosen marginal approximations.
\end{remark}

The remaining of this section is devoted for the lemmas of the above theorems. The following two lemmas are about $\Gamma$-convergence criterion. Since they are standard, we omit the proof.

\begin{lemma}\label{lem: gamma convergence lemma}
$F$ is the $\Gamma$-limit of $\{F_n\}$ if and only if
\begin{enumerate}
    \item[(i)] For any $x\in \mathcal{X}$ and any sequence $x_n \rightarrow x$, 
    \[
        F(x) \leq \liminf_{n \rightarrow \infty} F_n(x_n). 
    \]
    \item[(ii)] For any $x\in \mathcal{X}$, there is a sequence $x_n \rightarrow x$ such that 
    \[
        F(x) \geq \limsup_{n \rightarrow \infty} F_n(x_n).
    \]
\end{enumerate}
\end{lemma}

\begin{lemma}\label{lem: gamma-convergence}
Let $\{F_n\}$ be a sequence of functionals. Assume that there exists a compact $K \subseteq \mathcal{X}$ such that
\[
    \inf_{\mathcal{X}} F_n = \inf_K F_n
\]
for all $n \in \mathbb{N}$. If $F=\Gamma \text{-}\lim F_n$, then
\[
    \inf_{\mathcal{X}} F = \lim_{n \rightarrow \infty} \inf_{\mathcal{X}} F_n.
\]
Furthermore, if $\{x_n\}$ is a precompact sequence of a minimizer of $F_n$, then every of its cluster points is a minimizer of $F$. 
\end{lemma}

Recall that $\hat{Q}_n$ is the uniform ansatz given $\hat{P}_{\mathbb{X}, n}$, i.e.,
\[
    \hat{Q}_n (\cdot):= \int_{\mathbb{X}}\mathrm{Unif}_{x}(\cdot)\hat{P}_{\mathbb{X}, n}(\diff x).
\]
Since $g$ is smooth, one can show that $\hat{Q}_n \rightarrow Q$ weakly as $\hat{P}_{\mathbb{X}, n} \rightarrow P_{\mathbb{X}}$ weakly.

\begin{proposition}\label{prop: weak convergence of hat Q}
If $\hat{P}_{\mathbb{X}, n} \rightarrow P_{\mathbb{X}}$ weakly as $n \rightarrow \infty$, then $\hat{Q}_n \rightarrow Q$ weakly as $n \rightarrow \infty$.   
\end{proposition}

\begin{proof}
By \Cref{lem: weak convergence of uniform ansatz}, $x \mapsto \mathrm{Unif}_{x}(\cdot)$ is weakly continuous. For any $f\in C(\mathbb{U} \times\mathbb{V})$, let
\[
    Kf(x):=\int_{\mathbb{U} \times\mathbb{V}} f(z)\mathrm{Unif}_{x}(\diff u, \diff v).
\]
Weak continuity of $K$ implies that $Kf$ is continuous.
Moreover, compactness of $\mathbb{U} \times\mathbb{V}$ gives
\[
    |Kf(x)|\leq \|f\|_\infty,
\]
so $Kf\in C_b(\mathbb{X})$. Thus, if $\hat{P}_{\mathbb{X},n} \longrightarrow P_{\mathbb{X}}$ weakly, then
\[
    \int_{\mathbb{U} \times\mathbb{V}} f \diff \hat{Q}_n
    =
    \int_{\mathbb{X}}Kf(x)\,
        \hat{P}_{\mathbb{X},n}(\diff x)
    \longrightarrow
    \int_{\mathbb{X}}Kf(x)\,
        P_{\mathbb{X}}(\diff x)
    =
    \int_{\mathbb{U} \times\mathbb{V}} f \diff Q.
\]
This completes the proof.
\end{proof}

\begin{lemma}[$\Gamma$-convergence of $f$-divergence projection]\label{lem: gamma-convergence of f-divergence}
Assume that $\hat{P}_{\mathbb{X},n} \longrightarrow P_{\mathbb{X}}$ and $\hat{P}_{\mathbb{V},m} \longrightarrow P_{\mathbb{V}}$ weakly, \Cref{assumption: non-emptiness} holds, and, for every $\rho\in\Pi(P_{\mathbb{V}},P_{\mathbb{X}},g)$ such that
$D_f(\rho\mid \mid Q)<\infty$, there exist, for all
sufficiently large $n$ and $m$, measures $\rho_{n,m}\in \Pi ( \hat{P}_{\mathbb{V},m}, \hat{P}_{\mathbb{X},n}, g )$ such that $\rho_{n,m}\longrightarrow\rho$ as $n,m\rightarrow\infty$, and
\[
    \limsup_{n,m\rightarrow\infty} D_f(\rho_{n,m}\mid \mid \hat{Q}_n) \leq D_f(\rho\mid \mid Q).
\]
Then, under weak topology,
\[
    \Gamma\text{-}\lim_{n,m\rightarrow\infty} \left( D_f(\,\cdot\,\mid\mid\hat{Q}_n) + \iota_{\Pi( \hat{P}_{\mathbb{V},m}, \hat{P}_{\mathbb{X},n}, g )} \right) = D_f(\,\cdot\,\mid\mid Q) + \iota_{\Pi( P_{\mathbb{V}}, P_{\mathbb{X}}, g)}.
\]
\end{lemma}

\begin{proof}
Let
\[
    F_{n,m}(\rho)
    :=
    D_f(\rho\mid\mid\hat{Q}_n)
    +
    \iota_{\Pi(
        \hat{P}_{\mathbb{V},m},
        \hat{P}_{\mathbb{X},n},
        g
    )}(\rho), \quad 
    F(\rho)
    :=
    D_f(\rho\mid\mid Q)
    +
    \iota_{\Pi(
        P_{\mathbb{V}},
        P_{\mathbb{X}},
        g
    )}(\rho).
\]
Fix arbitrary sequences $n_k\rightarrow\infty$ and $m_k\rightarrow\infty$. In the following, we shall show that (i) and (ii) of \Cref{lem: gamma convergence lemma} are satisfied.

To prove (i) of \Cref{lem: gamma convergence lemma}, let $\rho_k\longrightarrow\rho$ weakly, and set
\[
    L:=\liminf_{k\rightarrow\infty}F_{n_k,m_k}(\rho_k).
\]
If $L= \infty$, the desired inequality is immediate. Otherwise, passing to a subsequence attaining this $\liminf$ and relabeling, without loss of generality, one can assume that for all $k$, $\rho_k \in \Pi(\hat{P}_{\mathbb{V},m_k}, \hat{P}_{\mathbb{X},n_k}, g)$, $D_f(\rho_k \mid \mid \hat{Q}_{n_k}) < \infty$ and  $F_{n_k,m_k}(\rho_k)\longrightarrow L$ as $k \to \infty$. Observe that $\rho_k\longrightarrow\rho$ with $\rho \in \Pi(P_{\mathbb{V}}, P_{\mathbb{X}}, g)$ by (i) of \Cref{lem: stability of constraints}, and $\hat{Q}_{n_k}\longrightarrow Q$ by \Cref{prop: weak convergence of hat Q}. Since $f$-divergence is jointly weakly lower semicontinuous, it in turn implies
\[
    F(\rho)
    =
    D_f(\rho\mid\mid Q)
    \leq
    \liminf_{k\rightarrow\infty}
        D_f(\rho_k\mid\mid\hat{Q}_{n_k})
    =
    L.
\]
This proves (i) of \Cref{lem: gamma convergence lemma}.

To prove (ii) of \Cref{lem: gamma convergence lemma}, fix $\rho\in\mathcal{P}(\mathbb{U} \times \mathbb{V})$. If $F(\rho)= \infty$, the constant sequence $\rho_k=\rho$ satisfies
\[
    \rho_k\longrightarrow\rho,
    \quad
    \limsup_{k\rightarrow\infty}F_{n_k,m_k}(\rho_k)
    \leq F(\rho).
\]
Assume now that $F(\rho)<\infty$. Then
\[
    \rho\in\Pi(P_{\mathbb{V}},P_{\mathbb{X}},g),
    \quad
    D_f(\rho\mid\mid Q)<\infty.
\]
By the assumption, there exist feasible measures $\rho_{n,m}$, for all sufficiently large $n,m$, such that
\[
    \rho_{n,m}\longrightarrow\rho,
    \quad
    \limsup_{n,m\rightarrow\infty}
        D_f(\rho_{n,m}\mid\mid\hat{Q}_n)
    \leq
    D_f(\rho\mid\mid Q).
\]
Set $\rho_k:=\rho_{n_k,m_k}$ for all sufficiently large
$k$, choosing the finitely many remaining terms arbitrarily.
Then $\rho_k\longrightarrow\rho$, and its feasibility yields
\[
    \begin{aligned}
    \limsup_{k\rightarrow\infty}F_{n_k,m_k}(\rho_k)
    &=
    \limsup_{k\rightarrow\infty}
        D_f(\rho_{n_k,m_k}\mid\mid\hat{Q}_{n_k})\\
    &\leq
    \limsup_{n,m\rightarrow\infty}
        D_f(\rho_{n,m}\mid\mid\hat{Q}_n)\\
    &\leq
    D_f(\rho\mid\mid Q)
    =F(\rho),
    \end{aligned}
\]
which proves (ii) of \Cref{lem: gamma convergence lemma}. This completes the proof.
\end{proof}

\begin{lemma}[$\Gamma$-convergence of optimal transport]\label{lem: gamma-convergence of optimal transport}
Assume that $\hat{P}_{\mathbb{X},n} \longrightarrow P_{\mathbb{X}}$ and $\hat{P}_{\mathbb{V},m} \longrightarrow P_{\mathbb{V}}$ weakly, and \Cref{assumption: strict convexity of cost function} and \Cref{assumption: non-emptiness} hold. Assume further that for every $\rho\in\Pi(P_{\mathbb{V}},P_{\mathbb{X}},g)$ such that $C(\rho, Q) < \infty$, there exist, for all sufficiently large $n$ and $m$, measures $\rho_{n,m}\in \Pi (\hat{P}_{\mathbb{V},m},\hat{P}_{\mathbb{X},n},g )$ such that $\rho_{n,m}\longrightarrow\rho$ weakly as $n,m\rightarrow\infty$ and
\[
    \liminf_{n,m \rightarrow \infty} C(\rho_{n,m}, \hat{Q}_n) < \infty.
\]
Then, with respect to the weak topology,
\begin{equation}\label{eq: gamma-convergence}
    \Gamma \text{-}\lim_{n,m \rightarrow \infty} \left\{C(\cdot, \hat{Q}_n) + \iota_{\Pi(\hat{P}_{\mathbb{V},m}, \hat{P}_{\mathbb{X},n}, g)} \right\} = C(\cdot, Q) + \iota_{\Pi(P_{\mathbb{V}}, P_{\mathbb{X}}, g)}(\cdot).
\end{equation}    
\end{lemma}

\begin{proof}
Let
\[
    F_{n,m}(\rho)
    :=
    C(\rho, \hat{Q}_n)
    +
    \iota_{\Pi(
        \hat{P}_{\mathbb{V},m},
        \hat{P}_{\mathbb{X},n},
        g
    )}(\rho), \quad
    F(\rho)
    :=
    C(\rho, Q)
    +
    \iota_{\Pi(
        P_{\mathbb{V}},
        P_{\mathbb{X}},
        g
    )}(\rho).
\]
Assume that $n_k, m_k \to \infty$ as $k \to \infty$.

First, let us check (i) of \Cref{lem: gamma convergence lemma}. Let $\rho_k \rightarrow \rho$ weakly, and set
\[
    L:= \liminf_{k \rightarrow \infty} F_{n_k, m_k}(\rho_k).
\]
If $L= \infty$, nothing needs to be proved. Otherwise, passing to a subsequence, without loss of generality, assume that
\[
    F_{n_k,m_k}(\rho_k)<\infty
    \quad\text{for every }k,
    \quad
    F_{n_k,m_k}(\rho_k)\longrightarrow L.
\]
Since $F_{n_k,m_k}(\rho_k)<\infty$, $\rho_k \in \Pi(\hat{P}_{\mathbb{V},m_k}, \hat{P}_{\mathbb{X},n_k}, g)$. By (i) of \Cref{lem: stability of constraints}, $\rho \in \Pi(\hat{P}_{\mathbb{V}}, \hat{P}_{\mathbb{X}}, g)$. Also, by \Cref{prop: weak convergence of hat Q}, $\hat{Q}_n \rightarrow Q$ weakly. Observe that $C(\cdot; \cdot)$ is lower semicontinuous with respect to both variables, hence,
\begin{equation*}\label{eq: l.s.c. of Phi}
    C(\rho, Q) \leq \liminf_{k \rightarrow \infty} C(\rho_k, \hat{Q}_{n_k}).
\end{equation*}
This implies that
\[
    F(\rho) = C(\rho, Q) \leq \liminf_{k \rightarrow \infty} C(\rho_k, \hat{Q}_{n_k})=L.
\]

Regarding (ii) of \Cref{lem: gamma convergence lemma}, it holds trivially if $\rho \notin \Pi(P_{\mathbb{V}}, P_{\mathbb{X}}, g)$. Suppose $\rho \in \Pi(P_{\mathbb{V}}, P_{\mathbb{X}}, g)$ and $F(\rho) < \infty$. By the prescribed assumption, there is a sequence of $\rho_k \in \Pi(P_{\mathbb{V}, m_k}, \hat{P}_{\mathbb{X},n_k}, g)$ such that $\rho_k \to \rho$.
%Note that under weak topology, both of the closures of $\{ P_{\mathbb{V}, m}\}$ and $\{ \hat{P}_{\mathbb{X},n}\}$ are weakly compact. Let $A$ and $B$ be the corresponding closures, respectively. By \Cref{lemma: compactness of coupling}
%\[
%    \Pi(A, B, g):=\left\{ \rho \in \mathcal{P}(\mathbb{U} \times \mathbb{V}) : \rho_\mathbb{V} \in A, g_\# \rho \in B \right\}.
%\]
%is also weakly compact. This allows one to pick $\rho_k \in \Pi(P_{\mathbb{V}, m_k}, \hat{P}_{\mathbb{X},n_k}, g) \subseteq \Pi(A, B, g)$ which converges to $\rho$ for all but finitely many. %: otherwise, one can extract a convergent subsequence $\rho_{n_j} \notin \Pi(P_{\mathbb{V}, m_j}, P_{\mathbb{X},n_j}, g)$, which contradicts to the facts that $P_{\mathbb{V}, m_j} \rightarrow P_{\mathbb{V}}, P_{\mathbb{X},n_j} \rightarrow P_{\mathbb{X}}$ and $\rho \in \Pi(\hat{P}_{\mathbb{V},m}, \hat{P}_{\mathbb{X},n}, g)$. Discard finitely many such $n_j$'s for which the above fails. 
For each $k$, let $\gamma_k \in \Pi(\rho_k, \hat{Q}_{n_k})$ be an optimal coupling achieving $C(\rho_k, \hat{Q}_{n_k})$. Since $\liminf_{k \rightarrow \infty} C(\rho_{n_k}, \hat{Q}_{n_k}) < \infty$, by \cite{villani2008optimal}[Theorem 5.20], one can find a convergent subsequence $\gamma_{k_j} \rightarrow \gamma \in \Pi(\rho, Q)$ which is an optimal coupling achieving $C(\rho, Q)$. Let's relabel appropriately and $\gamma_k \rightarrow \gamma$, which is optimal for $C(\rho, Q)$. These choices imply that 
\[
    C(\rho, Q) + \iota_{\Pi(P_{\mathbb{V}}, P_{\mathbb{X}}, g)}(\rho) = \lim_{k \rightarrow \infty} \left( C(\rho_k, \hat{Q}_k) + \iota_{\Pi(P_{\mathbb{V}, m_k}, P_{\mathbb{X}, n_k}, g)}(\rho_k) \right),
\]
which shows (ii) of \Cref{lem: gamma convergence lemma} is satisfied. This completes the proof. 
\end{proof}

Recall $\mathcal{A}_{n,m} := \mathcal{G} ( \Pi(\hat{P}_{\mathbb{V},m}, \hat{P}_{\mathbb{X},n},g) )$, $\mathcal{A} := \mathcal{G} ( \Pi(P_{\mathbb{V}},P_{\mathbb{X}},g))$, and a functional \eqref{eq: weak OT functional}:
\begin{equation*}
    \mathcal{P}(\mathbb{U} \times \mathbb{V} \times \mathbb{X}) \owns \gamma \longmapsto J(\gamma)  := \int_{\mathbb{X}}  C( \gamma_x, \mathrm{Unif}_{x})   \gamma_{\mathbb{X}}(\diff x). 
\end{equation*}
By \eqref{eq: lifting equality}, it suffices to prove
\[
    \Gamma \text{-}\lim_{n,m \rightarrow \infty} \left\{J(\cdot) + \iota_{\mathcal{A}_{n,m}} \right\} = J(\cdot) + \iota_{\mathcal{A}}(\cdot).
\]

\begin{lemma}[$\Gamma$-convergence of weak optimal transport]\label{lem: gamma convergence of localized}
Assume that $\hat{P}_{\mathbb{X},n} \longrightarrow P_{\mathbb{X}}$ and $\hat{P}_{\mathbb{V},m} \longrightarrow P_{\mathbb{V}}$ weakly and \Cref{assumption: strict convexity of cost function} and \Cref{assumption: non-emptiness} hold. Assume further that, for every $\gamma\in\mathcal{A}$ with $J(\gamma)<\infty$, there exists a sequence $\gamma_{n,m}\in\mathcal{A}_{n,m}$ such that $\gamma_{n,m} \longrightarrow \gamma$ weakly, and
\[
    \limsup_{n,m\rightarrow\infty} J(\gamma_{n,m}) \leq J(\gamma).
\]
Then, under weak topology,
\[
    \Gamma \text{-}\lim_{n,m \rightarrow \infty} \left\{J(\cdot) + \iota_{\mathcal{A}_{n,m}} \right\} = J(\cdot) + \iota_{\mathcal{A}}(\cdot).
\]
\end{lemma}

\begin{proof}
Assume that $n_k, m_k \to \infty$ as $k \to \infty$. As similar before, let
\[
    F_{k}(\gamma) := J(\gamma) + \iota_{\mathcal{A}_{n_k, m_k}}(\gamma), \quad F(\rho) := J(\gamma) + \iota_{\mathcal{A}}(\gamma).
\]

For (i) of \Cref{lem: gamma convergence lemma}, let $\gamma_{k} \longrightarrow \gamma$ weakly. If $\liminf_{k\rightarrow\infty} F_{k}(\gamma_k)= \infty,$ it immediately holds. Otherwise, pass to a subsequence attaining the finite
$\liminf$, along which $\liminf_{k\rightarrow\infty} F_{k}(\gamma_k) = L < \infty$. (ii) of \Cref{lem: stability of constraints} implies $\gamma\in\mathcal{A}$. \Cref{lem: l.s.c. of WOT} implies that $J$ is lower semicontinuous. Therefore, (i) of \Cref{lem: gamma convergence lemma} turns out to be satisfied.

For (ii) of \Cref{lem: gamma convergence lemma}, fix $\gamma$.
If $F(\gamma)= \infty$, the constant sequence is sufficient. If $F(\gamma) < \infty$, the assumed feasible recovery sequence $\gamma_{k}\in\mathcal{A}_{n_k,m_k}$ satisfies $\gamma_{k} \to \gamma$ weakly and
\[
    \limsup_{k \to \infty} J(\gamma_k) \leq J(\gamma).
\]
These imply that
\[
    \limsup_{k \to \infty} F_k(\gamma_k) = \limsup_{k \to \infty} J(\gamma_k) \leq J(\gamma) = F(\gamma),
\]
by (ii) of \Cref{lem: gamma convergence lemma} holds. This completes the proof.
\end{proof}

\begin{lemma}\label{lem: stability of constraints}
Let $n_k, m_k \rightarrow \infty$ as $k \rightarrow \infty$. 
\begin{enumerate}
    \item[(i)] If $\rho_k \longrightarrow \rho$ weakly such that $\rho_k \in \Pi(\hat{P}_{\mathbb{V},m_k},\hat{P}_{\mathbb{X},n_k},g)$, then $\rho\in\Pi(P_{\mathbb{V}},P_{\mathbb{X}},g)$.
    \item[(ii)] If $\gamma_k \longrightarrow \gamma$ weakly such that $\gamma_k \in \mathcal{G}(\Pi(\hat{P}_{\mathbb{V},m_k},\hat{P}_{\mathbb{X},n_k},g))$, then $\gamma \in \mathcal{G}(\Pi(P_{\mathbb{V}},P_{\mathbb{X}},g))$.
\end{enumerate}
\end{lemma}

\begin{proof}
(i) Since $\rho_k \in \Pi(\hat{P}_{\mathbb{V},m_k},\hat{P}_{\mathbb{X},n_k},g)$,
\[
    (\rho_k)_{\mathbb{V}}
    =\hat{P}_{\mathbb{V},m_k},
    \quad
    g_\#\rho_k=\hat{P}_{\mathbb{X},n_k}.
\]
Since the coordinate projection and $g$ are continuous,
weak convergence of $\rho_k$ implies
\[
    (\rho_k)_{\mathbb{V}}\longrightarrow\rho_{\mathbb{V}}=P_{\mathbb{V}},
    \quad
    g_\#\rho_k\longrightarrow g_\#\rho=P_{\mathbb{X}}
\]
weakly. Thus $\rho\in\Pi(P_{\mathbb{V}},P_{\mathbb{X}},g)$.

(ii) Let $p:\mathbb{U} \times \mathbb{V}\times\mathbb{X}\rightarrow \mathbb{U} \times \mathbb{V}$ be the
coordinate projection and define
\[
    \rho_k:=(p)_\#\gamma_k,
    \quad
    \rho:=(p)_\#\gamma.
\]
Then $\rho_k\longrightarrow\rho$ and
$\gamma_k=\mathcal{G}(\rho_k)$.
Continuity of $\mathcal{G}$ and uniqueness of weak
limits imply
\[
    \gamma=\mathcal{G}(\rho).
\]
Moreover,
\[
    (\rho_k)_{\mathbb{V}}
    =\hat{P}_{\mathbb{V},n_k},
    \quad
    g_\#\rho_k=\hat{P}_{\mathbb{X},n_k}.
\]
Passing to the limit gives
\[
    \rho_{\mathbb{V}}=P_{\mathbb{V}},
    \quad
    g_\#\rho=P_{\mathbb{X}}.
\]
Thus $\rho\in\Pi(P_{\mathbb{V}},P_{\mathbb{X}},g)$,
and hence $\gamma\in\mathcal{A}$.        
\end{proof}

\begin{lemma}\label{lemma: compactness of coupling}
Let $M \subseteq \mathcal{P}(\mathbb{V})$ and $N \subseteq \mathcal{P}(\mathbb{X})$ be weakly compact, and $g$ be continuous. Then,
\[
    \Pi(M, N, g):=\left\{ \rho \in \mathcal{P}(\mathbb{U} \times \mathbb{V}) : \rho_\mathbb{V} \in M, g_\# \rho \in N \right\}.
\]
is weakly compact.    
\end{lemma}

\begin{proof}
Since $\mathbb{U}$ and $\mathbb{V}$ are compact, their product is
compact. Hence $\mathcal{P}(\mathbb{U}\times\mathbb{V})$ is weakly
compact by Prokhorov's theorem. Since $g$ is continuous, thus 
\[
    \mathcal{G}:\mathcal{P}(\mathbb{U}\times\mathbb{V})
      \longrightarrow
      \mathcal{P}(\mathbb{V})\times\mathcal{P}(\mathbb{X}),
    \quad
    \mathcal{G}(\rho):=(\rho_{\mathbb{V}},g_\#\rho),
\]
is continuous for the weak topologies. Indeed, for every
$\varphi\in C_b(\mathbb{V})$ and $\psi\in C_b(\mathbb{X})$,
\[
    \int_{\mathbb{V}}\varphi\diff \rho_{\mathbb{V}}
    =\int_{\mathbb{U}\times\mathbb{V}}\varphi(v)\diff \rho(u,v),
    \quad
    \int_{\mathbb{X}}\psi\diff (g_\#\rho)
    =\int_{\mathbb{U}\times\mathbb{V}}
      \psi\left(g(u,v)\right)\diff \rho(u,v),
\]
and both integrands on the right are bounded and continuous.

Since $M$ and $N$ are weakly compact, they are weakly closed.
Consequently,
\[
    \Pi(M,N,g)=\mathcal{G}^{-1}(M\times N)
\]
is a weakly closed subset of the weakly compact space
$\mathcal{P}(\mathbb{U}\times\mathbb{V})$, and is therefore weakly
compact.
\end{proof}

\section{Multimarginal optimal transport formula of \eqref{def: optimal transport projection}}\label{sec: multimarginal}
Solving \eqref{def: optimal transport projection} is not straightforward due to its projection nature. Problem \eqref{def: optimal transport projection} can be reformulated to a suitable \emph{multimarginal optimal transport} problem, which is an optimal transport with multiple (more than two) marginal distributions constraints. This formula does not contain projection, hence is solvable.

\begin{proposition}\label{prop:multi-marginal OT}
Assume that $c$ is continuous. Let $(u, v)$ and $(\tilde{u}, \tilde{v})$ be pairs of variables for $\rho$ and $Q$ in \eqref{def: optimal transport projection}, respectively. Define
\begin{equation}\label{eq:fiber-cost}
    \kappa_c((\tilde{u}, \tilde{v}),v,x) := \inf_{u: g(u,v)=x} c((u,v), (\tilde{u}, \tilde{v})), \quad \inf \emptyset= \infty.
\end{equation}
Then $\kappa_c$ is lower semicontinuous.

Consider the following multimarginal optimal transport problem:
\begin{equation}\label{eq:three-marginal OT}
    \min_{\gamma \in \Pi(Q,P_{\mathbb V},P_{\mathbb X})}\int \kappa_c((\tilde{u}, \tilde{v}),v,x)\diff \gamma((\tilde{u}, \tilde{v}),v,x)
\end{equation}
where
\begin{equation}\label{eq: lifted measure}
    \Pi(Q,P_{\mathbb V},P_{\mathbb X}) := \left\{ \gamma \in \mathcal{P}((\mathbb{U} \times \mathbb{V}) \times \mathbb{V} \times \mathbb{X} ) : (\mathrm{pr}_{\mathbb{U} \times \mathbb{V}})_\# \gamma = Q, (\mathrm{pr}_{\mathbb{V}})_\# \gamma = P_{\mathbb{V}}, (\mathrm{pr}_{\mathbb{X}})_\#\gamma = P_{\mathbb{X}} \right\}.
\end{equation}
Then,
\begin{equation}\label{eq: three marginal equivalence}
    \min_{\rho\in\Pi(P_{\mathbb V},P_{\mathbb X},g)} C(\rho,Q) = \min_{\gamma \in \Pi(Q,P_{\mathbb V},P_{\mathbb X})}\int \kappa_c((\tilde{u}, \tilde{v}),v,x)\diff \gamma((\tilde{u}, \tilde{v}),v,x).
\end{equation}

Also, there is a Borel map $u^\sharp$ on the set where $\kappa_c$ is finite such that
\[
    u^\sharp((\tilde{u}, \tilde{v}),v,x) \in \argmin_{u: g(u,v)=x} c((u,v), (\tilde{u}, \tilde{v})).
\]
For any minimizer $\gamma^*$ for \eqref{eq:three-marginal OT}, the measure
\begin{equation}\label{eq:fiber-recovery}
    \rho^\star = \bigl[((\tilde{u}, \tilde{v}),v,x)\mapsto(u^\sharp((\tilde{u}, \tilde{v}),v,x),v)\bigr]_\# \gamma^*
\end{equation}
minimizes \eqref{def: optimal transport projection}.
\end{proposition}

\begin{proof}
Since every nonempty fiber $\{u:g(u,v)=x\}$ is compact, the infimum in \eqref{eq:fiber-cost} is attained whenever it is finite.

To prove lower semicontinuity, let $((\tilde{u}, \tilde{v})_n,v_n,x_n)\rightarrow((\tilde{u}, \tilde{v}),v,x)$. If the lower limit of the corresponding costs is finite, pass to a subsequence realizing that lower limit and choose minimizing $u_n$. Compactness provides a further subsequence with $u_n\rightarrow u$. Continuity of $g$ gives
\[
    g(u,v)=x,\quad \kappa_c((\tilde{u}, \tilde{v}), v, x) \leq c((u,v), (\tilde{u}, \tilde{v})) = \lim_n c((u_n, v_n), (\tilde{u}_n, \tilde{v}_n)) = \lim_n\kappa_c((\tilde{u}_n, \tilde{v}_n),v_n,x_n),
\]
which verifies that $\kappa_c$ is lower semicontinuous.

The set of triples with nonempty fibers is compact, hence, on this set, the correspondence assigning the minimizing $u$-values has a Borel graph and nonempty compact sections. The measurable selection theorem for Borel sets with compact sections provides $u^\sharp$. One can extend it arbitrarily outside this set if necessary.

Given an optimal plan $\pi \in \Pi(\rho,Q)$ achieving $C(\rho, Q)$, let
\[
    \gamma :=  \bigl[((u,v), (\tilde{u}, \tilde{v}))\mapsto ((\tilde{u}, \tilde{v}),v,g(u,v))\bigr]_\# \pi.
\]
Then $\gamma \in \Pi(Q,P_{\mathbb V},P_{\mathbb X})$ and
\[
    \int \kappa_c((\tilde{u}, \tilde{v}), v, x) \diff \gamma \leq \int c((u, v), (\tilde{u}, \tilde{v})) \diff \pi.
\]
Conversely, any $\gamma\in\Pi(Q,P_{\mathbb V},P_{\mathbb X})$ with finite cost is concentrated on the set of nonempty fibers. The measure
\[
    \pi = \bigl[((\tilde{u}, \tilde{v}), v, x)\mapsto
 \left((u^\sharp((\tilde{u}, \tilde{v}),v,x),v), (\tilde{u}, \tilde{v}) \right)\bigr]_\#\gamma
\]
is admissible in $\Pi(\rho, Q)$ for some $\rho \in \mathcal{P}(\mathbb{U} \times \mathbb{V})$ and satisfies
\[
    \int c((u,v), (\tilde{u}, \tilde{v}))\diff \pi  = \int \kappa_c((\tilde{u}, \tilde{v}), v, x) \diff \gamma.
\]
This proves \eqref{eq: three marginal equivalence}.

The set $\Pi(Q,P_{\mathbb V},P_{\mathbb X})$ is weakly compact, and its objective is lower semicontinuous. Original feasibility supplies a finite-cost competitor, because the ground space is compact. Thus the minimum is attained, and the preceding lifting construction proves \eqref{eq:fiber-recovery}.
\end{proof}

\section{Existence of disintegration family without knowing $P$}
The following proposition shows the existence of the disintegration family of $P_{\mathbb{V}}$ along $g$ with respect to $P_{\mathbb{X}}$ if $P$ is given.

\begin{proposition}[Projection of a disintegration]\label{prop:projection of disintegration}
Let $P\in\mathcal P(\mathbb{U}\times\mathbb V)$ satisfy
\[
    (\operatorname{pr}_{\mathbb V})_\#P=P_{\mathbb V},
    \quad
    g_\#P=P_{\mathbb X}.
\]
Let $x\mapsto P_x$ be a disintegration of $P$ with respect to $g$, i.e.,
\[
    P
    =
    \int_{\mathbb X}P_x\,P_{\mathbb X}(\mathrm dx),
    \quad
    P_x(g^{-1}\{x\})=1
    \quad P_{\mathbb X}\text{-almost everywhere}.
\]
Define
\[
    G(v):=\{g(u,v):u\in\mathbb{U}\},
    \quad
    \nu_x:=(\operatorname{pr}_{\mathbb V})_\#P_x.
\]
Then $x\mapsto\nu_x$ is a Borel probability kernel satisfying
\[
    P_{\mathbb V}
    =
    \int_{\mathbb X}\nu_x\,P_{\mathbb X}(\mathrm dx),
    \quad
    \nu_x(G^{-1}\{x\})=1
    \quad P_{\mathbb X}\text{-almost everywhere}.
\]
Furthermore, $\{\nu_x\}$ is unique up to $P_{\mathbb{X}}$-almost everywhere.
\end{proposition}

\begin{proof}
For every $B\in\mathcal B(\mathbb V)$,
\[
    \nu_x(B)=P_x(\mathbb{U}\times B).
\]
Since $x\mapsto P_x$ is a Borel probability kernel,
$x\mapsto\nu_x(B)$ is Borel measurable. Thus
$x\mapsto\nu_x$ is a Borel probability kernel.
Moreover,
\begin{align*}
    \int_{\mathbb X}\nu_x(B)\,P_{\mathbb X}(\mathrm dx)
    =
    \int_{\mathbb X}
    P_x(\mathbb{U}\times B)\,P_{\mathbb X}(\mathrm dx) =
    P(\mathbb{U}\times B)
    =
    P_{\mathbb V}(B).
\end{align*}

For each $x\in\mathbb X$, the set
\[
    G^{-1}\{x\}
    =
    \operatorname{pr}_{\mathbb V}(g^{-1}\{x\})
\]
is compact and hence Borel. Furthermore,
\[
    g^{-1}\{x\}
    \subseteq
    \mathbb{U}\times G^{-1}\{x\}.
\]
Consequently, for $P_{\mathbb X}$-almost every $x$,
\[
    \nu_x(G^{-1}\{x\})
    =
    P_x(\mathbb{U}\times G^{-1}\{x\})
    \geq P_x(g^{-1}\{x\})
    =1.
\]
Since $\nu_x$ is a probability measure, equality follows. 

The $P_{\mathbb{X}}$-almost everywhere uniqueness follows directly from the that of $P_x$.
\end{proof}

\Cref{prop:projection of disintegration} does not hold $P$ is not accessible. However, a disintegration family of $P_{\mathbb{V}}$ along $g$ with respect to $P_{\mathbb{X}}$ still exists even if $P$ is not given. In the following, we prove this result.

Recall the multifunction $G:\mathbb V\rightarrow 2^{\mathbb X}$ by
\[
    G(v):=\{g(u,v):u\in\mathbb{U}\}.
\]
We then have
\[
    G^{-1}\{x\}
    :=
    \{v\in\mathbb V:x\in G(v)\}
    =
    \left\{
        v\in\mathbb V:
        \exists u\in\mathbb{U}
        \text{ such that }g(u,v)=x
    \right\}.
\]

First, two properties of $G$ are established. Then we verify that the projected conditional laws are supported on the sets $G^{-1}\{x\}$.

\begin{lemma}\label{lem:meas}
For every open set $O\subseteq\mathbb X$, the set
\[
    G^{-1}[O]
    :=
    \{v\in\mathbb V:G(v)\cap O\neq\varnothing\}
\]
is open in $\mathbb V$. In particular, $G$ is measurable in the sense that inverse images of open sets under this intersection convention are Borel.
\end{lemma}

\begin{proof}
Fix an open set $O\subseteq\mathbb X$. For each $u\in\mathbb{U}$, define
\[
    g_u:\mathbb V\rightarrow\mathbb X,
    \quad
    g_u(v):=g(u,v).
\]
The function $g_u$ is continuous. Moreover,
\begin{align*}
    G^{-1}[O] =
    \left\{
        v\in\mathbb V:
        \exists u\in\mathbb{U}
        \text{ such that }g(u,v)\in O
    \right\} =
    \bigcup_{u\in\mathbb{U}}g_u^{-1}[O].
\end{align*}
Each set $g_u^{-1}[O]$ is open, and an arbitrary union of open sets is open. This proves the assertion.
\end{proof}

\begin{remark}
\Cref{lem:meas} concerns open target sets. It does not assert that $G^{-1}[D]$ is Borel for every Borel set $D\subseteq\mathbb X$. That stronger property, used in
\cite[Definition 2.1]{fill2025}, does not follow from compactness and continuity alone. In particular, the existence proof below uses classical disintegration of
the given joint measure $P$, rather than an application of \cite[Theorem 2.4]{fill2025} requiring that stronger measurability assumption.
\end{remark}

\begin{lemma}\label{lem:graf}
The graph of $G$ is closed in the product topology of
$\mathbb V\times\mathbb X$.
\end{lemma}

\begin{proof}
Consider the continuous map
\[
    H:\mathbb{U}\times\mathbb V
    \longrightarrow\mathbb V\times\mathbb X,
    \quad
    H(u,v):=(v,g(u,v)).
\]
By the definition of $G$,
\[
    \operatorname{Graph}(G)
    =
    \{(v,x)\in\mathbb V\times\mathbb X:x\in G(v)\}
    =
    H(\mathbb{U}\times\mathbb V).
\]
Since $\mathbb{U}\times\mathbb V$ is compact, its
continuous image $\operatorname{Graph}(G)$ is compact.
The space $\mathbb V\times\mathbb X$ is Hausdorff,
so $\operatorname{Graph}(G)$ is closed.

Furthermore, for each $x\in\mathbb X$,
\[
    G^{-1}\{x\}
    =
    \operatorname{pr}_{\mathbb V}(g^{-1}\{x\}).
\]
The set $g^{-1}\{x\}$ is compact, being a closed subset
of $\mathbb{U}\times\mathbb V$. Its projection onto
$\mathbb V$ is therefore compact as well. In particular,
$G^{-1}\{x\}$ is a Borel subset of $\mathbb V$.

\end{proof}

\begin{theorem}[Existence of disintegration family]\label{Theorem:mult_dis}
There exists a Borel probability kernel $x\mapsto\nu_x\in\mathcal P(\mathbb V)$ such that
\[
    P_{\mathbb V}(B)
    =
    \int_{\mathbb X}\nu_x(B)\,
    P_{\mathbb X}(\diff x)
    \quad
    \text{for every }B\in\mathcal B(\mathbb V),
\]
and
\[
    \nu_x(G^{-1}\{x\})=1
    \quad P_{\mathbb X}\text{-almost everywhere}.
\]
One such family is given by
\[
    \nu_x
    :=
    (\operatorname{pr}_{\mathbb V})_\#
    P_x,
\]
or equivalently,
\[
    \nu_x(B)
    :=
    P_x(\mathbb{U}\times B),
    \quad B\in\mathcal B(\mathbb V).
\]
Thus $P_{\mathbb V}$ admits a measurable decomposition with respect to $P_{\mathbb X}$ whose conditional measures are supported on the inverse images of $G$.
\end{theorem}

\begin{proof}
Write $P_x:=P_x$ for the chosen disintegration
of $P$ with respect to $g$, and define
\[
    \nu_x:=(\operatorname{pr}_{\mathbb V})_\#P_x.
\]
Each $\nu_x$ is a probability measure on $\mathbb V$.
For every $B\in\mathcal B(\mathbb V)$,
\[
    \nu_x(B)=P_x(\mathbb{U}\times B).
\]
Since $x\mapsto P_x$ is a Borel probability kernel,
the map $x\mapsto\nu_x(B)$ is Borel measurable.
Hence $x\mapsto\nu_x$ is a Borel probability kernel.

The disintegration identity for $P$ gives
\begin{align*}
    \int_{\mathbb X}\nu_x(B)\,
    P_{\mathbb X}(\diff x)
    &=
    \int_{\mathbb X}
    P_x(\mathbb{U}\times B)\,
    P_{\mathbb X}(\diff x)\\
    &=
    P(\mathbb{U}\times B)
    =
    P_{\mathbb V}(B).
\end{align*}
This proves the required mixture identity.

It remains to verify the support condition.
For every $x\in\mathbb X$,
\[
    g^{-1}\{x\}
    \subseteq
    \mathbb{U}\times G^{-1}\{x\}.
\]
Indeed, if $g(u,v)=x$, then $x\in G(v)$ by
definition. Therefore, for $P_{\mathbb X}$-almost
every $x$,
\begin{align*}
    \nu_x(G^{-1}\{x\}) =
    P_x(\mathbb{U}\times G^{-1}\{x\}) \geq
    P_x(g^{-1}\{x\})
    =1.
\end{align*}
Since $\nu_x$ is a probability measure, equality holds.
Moreover, $G^{-1}\{x\}$ is closed by
Lemma~\ref{lem:graf}, so this also implies
\[
    \operatorname{supp}\nu_x
    \subseteq G^{-1}\{x\}
    \quad P_{\mathbb X}\text{-almost everywhere}.
\]
This completes the proof.

\end{proof}

\section{Deferred Proofs}\label{sec: deferred proofs}
Here, we present the deferred proofs. Recall the setting aforementioned in the beginning of this paper: let $\mathbb{U} \subset \mathbb{R}^{s}, \mathbb{V} \subset \mathbb{R}^{t}$ be compact sets, and there is an open set $\mathbb{O} \subseteq \mathbb{R}^{s+t}$ such that $\mathbb{U} \times \mathbb{V} \subset \mathbb{O}$. Suppose $\bar{g}: \mathbb{O} \longrightarrow \mathbb{R}^k$ is smooth such that $g= \bar{g}|_{\mathbb{U} \times \mathbb{V}}$, and $\mathbb{X} = g(\mathbb{U} \times \mathbb{V})$, which is a compact subset of $\mathbb{R}^k$. Assume that $\mathrm{rank} (Dg) = k$ on $\mathbb{U} \times \mathbb{V}$, and $\mathbb{U} \times \mathbb{V} = \bar{g}^{-1}(\mathbb{X})$. All lemmas of this section assume it.

\subsection{Preliminary Lemmas}
\begin{proposition}\label{prop: weakly compact and convex}
A feasible set $\Pi(P_{\mathbb{V}}, P_{\mathbb{X}}, g)$ defined in \eqref{eq: solution space} is weakly compact and convex.
\end{proposition}

\begin{proof}
Since $\mathbb{U} \times \mathbb{V}$ is compact, $\mathcal{P}(\mathbb{U} \times \mathbb{V})$ weakly compact. Since $\{ \rho : \rho_\mathbb{V}=P_{\mathbb{V}} \}$ is a closed subset of $\mathcal{P}(\mathbb{U} \times \mathbb{V})$, it suffices to show that $\{ g_\# \rho = P_{\mathbb{X}}\}$ is also closed. By a straightforward computation, it follows that for $\{ \rho_n \} \subseteq \{ \rho: g_\# \rho = P_{\mathbb{X}}\}$ such that $\rho_n \rightarrow \rho$ weakly and any continuous bounded function $\varphi : \mathbb{X} \rightarrow \mathbb{R}$,
\begin{align*}
    \int_\mathbb{X} \varphi(x) g_\#(\rho)(\diff x) = \int_{\mathbb{U} \times \mathbb{V}} \varphi(g(u, v)) \rho(\diff u, \diff v) = \lim_{n \rightarrow \infty} \int_{\mathbb{U} \times \mathbb{V}} \varphi(g(u, v)) \rho_n(\diff u, \diff v) = \int_\mathbb{X} \varphi(x) P_{\mathbb{X}}(\diff x),
\end{align*}
which shows $\{ \rho: g_\# \rho = P_{\mathbb{X}}\}$ is closed. Hence, $\Pi(P_{\mathbb{V}}, P_{\mathbb{X}}, g)$ is weakly compact.

Convexity is also direct. Taking $\rho^1$ and $\rho^2$ from a feasible set $\Pi(P_{\mathbb{V}}, P_{\mathbb{X}}, g)$, it is easy to check that for any $t \in [0,1]$
\[
    \int \varphi \diff (g_\# (t \rho^1 + (1-t)\rho^2) = \int (\varphi \circ g) \diff ((t \rho^1 + (1-t)\rho^2) = t\int (\varphi \circ g) \diff  \rho^1 + (1-t) \int (\varphi \circ g) \diff \rho^2,
\]
which shows that $g_\# (t \rho^1 + (1-t)\rho^2) = P_{\mathbb{X}}$. The marginal constraint can be shown similarly, hence omitted.
\end{proof}

The following lemma shows the convergence of the uniform distribution over each fibre $g^{-1}(x_n)$ to that over $g^{-1}(x)$ as $x_n \rightarrow x$. The assumption of the full rank of $Dg$ is crucial for this proof.

\begin{lemma}\label{lem: weak convergence of uniform ansatz}
Let $\{x_n\} \subset \mathbb{X}$ be a sequence converging to $x_\infty \in \mathbb{X}$. Then $\mathrm{Unif}_{x_n} \rightarrow \mathrm{Unif}_{x_\infty}$ weakly.

\begin{proof}
Let $l := s+t - k$. The preconditions on $\mathbb{U}, \mathbb{V}$ and $g$ imply that for any $x \in \mathbb{X}$, the inverse set $g^{-1}\{x\}$ is a nonempty, compact, smooth embedded manifold without boundary, of dimension $l$. For every $(u_0, v_0) \in g^{-1}\{x_\infty \}$, there exist local neighborhoods $V_{(u_0, v_0)} \subseteq \mathbb{R}^{s+t}$,  $W_{(u_0, v_0)} \subseteq \mathbb{R}^{l}$, $U_{(u_0, v_0)} \subseteq \mathbb{R}^{k}$ with $x_\infty \in U_{(u_0, v_0)}$ and $C^1$ diffeormorphic parametrization $\Phi_{(u_0, v_0)} : W_{(u_0, v_0)} \times U_{(u_0, v_0)} \longrightarrow V_{(u_0, v_0)}$ such that
\[
    g( \Phi_{(u_0, v_0)}((u, v),x)) = x.
\]
Hence, locally,
\[
    g^{-1} \{x\} \cap V_{(u_0, v_0)} = \{\Phi_{(u_0, v_0)}((u, v),x) : (u, v) \in W_{(u_0, v_0)} \}.
\]
Since $g^{-1}\{x\}$ is compact, choose finitely many such charts $(V_i, W_i, U_i, \Phi_i)_{i=1}^N$ covering $g^{-1}\{x\}$. Thus, there is $\delta > 0$ such that for any $x \in B(x_\infty, \delta)$, we have
\[
    g^{-1} \{x\} \subseteq \bigcup_{i=1}^N V_i.
\]
Let $\{ \psi_i \}_{i=1}^N$ be $C^1$ a partition of unity subordinate to $\{ V_i \}_{i=1}^N$ on a neighborhood of $g^{-1} \{x_\infty\}$. For any bounded continuous test function $\varphi \in C(\mathbb{U} \times \mathbb{V})$, we have
\[
    \int_{g^{-1}\{x \}} \varphi(u, v) \diff \Haus_{\mathbb{R}^{s+t}}^l = \sum_{i=1}^N \int_{g^{-1}\{x \}} \varphi(u, v) \psi_i (u, v) \diff \Haus_{\mathbb{R}^{s+t}}^l.
\]
For each $i$-th chart, by the area formula,
\[
    \int_{g^{-1}\{x \}} \varphi(u, v) \psi_i (u, v) \diff\Haus_{\mathbb{R}^{s+t}}^l = \int_{W_i} \varphi(\Phi_i((u, v),x)) \psi_i(\Phi_i((u, v),x)) J_i((u, v),x) \diff (u, v)
\]
where
\[
    J_i((u, v),x) = \left( \text{det} \left[ D_{(u, v)} \Phi_i((u, v),x)^T D_{(u, v)} \Phi_i((u, v),x) \right] \right)^{\frac{1}{2}}.
\]
Consider $x_n \rightarrow x_\infty$ such that $x_n \in B(x_\infty, \delta)$ for all $n$. Then
\[
    \lim_{n \rightarrow \infty }\Phi_i((u, v),x_n) = \Phi_i((u, v),x_\infty), \quad \lim_{n \rightarrow \infty }J_i((u, v),x_n) = J_i((u, v),x_\infty)
\]
locally uniformly over $W_i$. Therefore, by the dominated convergence theorem,
\begin{align*}
    \lim_{n \rightarrow \infty }\int_{W_i} \varphi(\Phi_i((u, v),x_n)) \psi_i(\Phi_i((u, v),x_n)) J_i((u, v),x_n) \diff (u, v)\\
    = \int_{W_i} \varphi(\Phi_i((u, v),x_\infty)) \psi_i(\Phi_i((u, v),x_\infty)) J_i((u, v),x_\infty) \diff (u, v),
\end{align*}
which implies that
\[
    \lim_{n \rightarrow \infty }\int_{g^{-1}\{x_n \}} \varphi(u, v) \psi_i (u, v) \diff \Haus_{\mathbb{R}^{s+t}}^l =  \int_{g^{-1}\{x_\infty\}} \varphi(u, v) \psi_i (u, v) \diff \Haus_{\mathbb{R}^{s+t}}^l.
\]
Summing over $i$, it follows that
\[
    \lim_{n \rightarrow \infty }\int_{g^{-1}\{x_n \}} \varphi(u, v) \diff \Haus_{\mathbb{R}^{s+t}}^l = \int_{g^{-1}\{x_\infty \}} \varphi(u, v) \diff \Haus_{\mathbb{R}^{s+t}}^l.
\]
In particular, we have 
\[
    \lim_{n \rightarrow \infty }\Haus_{\mathbb{R}^{s+t}}^l (g^{-1}\{x_n \}) = \Haus_{\mathbb{R}^{s+t}}^l (g^{-1}\{x_\infty \}).
\]
Since $0 < \Haus_{\mathbb{R}^{s+t}}^l (g^{-1}\{x \}) < \infty$ for all $x \in \mathbb{X}$ (in fact, one can bound lower and upper bounds uniformly), it turns out that
\begin{align*}
    \lim_{n \rightarrow \infty }\int_{\mathbb{U} \times \mathbb{V}} \varphi(u, v) \diff \mathrm{Unif}_{x_n} &= \lim_{n \rightarrow \infty } \frac{\int_{g^{-1}\{x_n\}} \varphi(u, v) \diff \Haus_{\mathbb{R}^{s+t}}^l}{\Haus_{\mathbb{R}^{s+t}}^l (g^{-1}\{x_n \})}\\
    &= \frac{\int_{g^{-1}\{x_\infty\}} \varphi(u, v) \diff \Haus_{\mathbb{R}^{s+t}}^l}{\Haus_{\mathbb{R}^{s+t}}^l (g^{-1}\{x_\infty \})}\\
    &= \int_{\mathbb{U} \times \mathbb{V}} \varphi(u, v) \diff \mathrm{Unif}_{x_\infty},
\end{align*}
which completes the proof.
\end{proof}
\end{lemma}

A next lemma is the chain rule for $f$-divergence. A discrete case is proved in \cite{chain_rule_f_divergence}.

\begin{lemma}[Chain rule for $f$-divergence]\label{lem: chain rule for f-divergence}
Let \(P_{XY}\ll Q_{XY}\) be probability measures on a product of
standard Borel spaces. Let \(P_x\) and \(Q_x\) denote their respective
conditional laws of \(Y\) given \(X=x\). Write \(r(x)=\frac{\diff P_X(x)}{\diff Q_X(x)}\), and for \(a>0\) define
\[
f_a(t)=\frac{f(at)-f(a)}{a}.
\]
Then, with equality in \([0,\infty]\),
\[
D_f(P_{XY}\mid \mid Q_{XY})
=
D_f(P_X\mid \mid Q_X)
+
\int_{\{r>0\}} D_{f_{r(x)}}(P_x\mid \mid Q_x)\,P_X(dx).
\]
\end{lemma}

\begin{proof}
Each \(f_a\) is convex and satisfies \(f_a(1)=0\).
Adding \(c(t-1)\) to \(f\) adds the same term to each \(f_a\)
and leaves all the divergences unchanged. By subtracting a
supporting line at \(1\), we may therefore assume \(f\geq 0\).

Let \(L(x,y)=\frac{\diff P_{XY}}{\diff Q_{XY}}(x,y)\).
Integrating over \(y\) gives
\[
r(x)=\int L(x,y)\,Q_x(dy)
\qquad\text{for \(Q_X\)-almost every \(x\)}.
\]
Disintegrating \(P_{XY}=L\,Q_{XY}\) then gives, on \(\{r>0\}\),
\[
s_x(y):=\frac{\diff P_x}{\diff Q_x}(y)=\frac{L(x,y)}{r(x)}
\]
for \(Q_X\)-almost every \(x\) and \(Q_x\)-almost every \(y\).

For such \(x\), the definition of \(f_{r(x)}\) yields
\begin{align*}
\int f(L(x,y))\,Q_x(dy)
&=\int f(r(x)s_x(y))\,Q_x(dy)\\
&=f(r(x))+r(x)\int f_{r(x)}(s_x(y))\,Q_x(dy)\\
&=f(r(x))+r(x)D_{f_{r(x)}}(P_x\mid \mid Q_x).
\end{align*}
The conditional divergence is nonnegative by Jensen's inequality,
since \(\int s_x\,\diff Q_x=1\). On \(\{r=0\}\), the nonnegative
likelihood ratio \(L(x,\cdot)\) is zero \(Q_x\)-almost surely, so
the left-hand side is simply \(f(0)=f(r(x))\). The term \(f(r(x))\)
integrates to \(D_f(P_X\mid \mid Q_X)\), and the remaining term is integrated
against \(r(x)Q_X(dx)=P_X(dx)\). This proves the identity.
\end{proof}

\begin{remark}[KL special case]
For \(f(t)=t\log t\),
\[
f_a(t)=t\log t+(t-1)\log a.
\]
The added linear term integrates to zero, so \(D_{f_a}=D_{\mathrm{KL}}\).
Thus the conditional term uses the same divergence, recovering the
usual KL chain rule.    
\end{remark}

We end this subsection by stating the $\Gamma$-convergence of $f$-divergence. To the best our knowledge, there is no result yet in the literature on the $\Gamma$-convergence of $f$-divergence. \Citet{Mariani_Gammaconvergence_LDP18} proves the $\Gamma$-convergence of KL-divergence. AI tools (ChatGPT 6.2) were used to draft parts of the proofs

\begin{proposition}[$\Gamma$-convergence of $f$-divergence]\label{prop: gamma_convergence of f-divergence}
Let \(S\) be a Polish space, and suppose \(Q_n\rightarrow Q\) weakly in
\(\mathcal P(S)\). Let \(f:[0,\infty)\to(-\infty,\infty]\) be proper,
lower semicontinuous, and convex, with \(f(1)=0\).
For the Lebesgue decomposition \(P=hR+P^\perp\), where \(P^\perp\perp R\),
define
\[
D_f(P\mid \mid R)=\int f(h)\,dR+f_\infty P^\perp(S),
\qquad
f_\infty=\lim_{t\to\infty}\frac{f(t)}{t},
\]
with \(0\cdot\infty=0\). Then, under the weak topology on \(\mathcal P(S)\),
\[
    \Gamma\text{-}\lim_{n \to \infty} D_f(\cdot \mid \mid Q_n) = D_f( \cdot \mid \mid Q).
\]
\end{proposition}

\begin{proof}
We will show \Cref{lem: gamma convergence lemma}. For (i) of \Cref{lem: gamma convergence lemma}, it follows trivially thanks to lower semicontinuity of $f$-divergence for both variables.

For (ii) of \Cref{lem: gamma convergence lemma}, fix \(P=hQ+P^\perp\), and choose a Borel set \(A\) with \(Q(A)=0\)
and \(P^\perp(S\setminus A)=0\). By Skorokhod's representation
theorem, there are random variables \(Z_n\sim Q_n\) and \(Z\sim Q\)
on a common probability space such that \(Z_n\to Z\) almost surely.

Let \(K_n(x,\cdot)\) be a regular conditional law of \(Z_n\) given
\(Z=x\), modified to equal \(\delta_x\) on \(A\). Here
\(RK(B)=\int K(x,B)\,R(dx)\) denotes the law obtained by applying a
Markov kernel \(K\) to \(R\). Then \(QK_n=Q_n\) and
\(P^\perp K_n=P^\perp\). Set \(P_n=PK_n\). For every
\(\varphi\in C_b(S)\),
\[
\int\varphi\,\diff P_n
=\mathbb E[h(Z)\varphi(Z_n)]+\int\varphi\,\diff P^\perp
\longrightarrow \int\varphi\,\diff P
\]
by dominated convergence, since \(h(Z)\) is integrable. Thus
\(P_n \rightarrow P\) weakly.

Write \(Ku(x)=\int u(y)\,K(x,dy)\).
For every \(u\in C_b(S)\), Jensen's inequality gives
\begin{align*}
\int u\,\diff(PK)-\int G^*(u)\,\diff(PK+QK)
&=\int Ku\,\diff P-\int K(G^*\circ u)\,\diff(P+Q)\\
&\le \int Ku\,\diff P-\int G^*(Ku)\,\diff(P+Q)\\
&\le D_f(P\mid \mid Q),
\end{align*}
where the last step is Fenchel's inequality for the bounded
measurable test function \(Ku\). Taking the supremum gives
\(D_f(PK\mid \mid QK)\le D_f(P\mid \mid Q)\). Applying this to \(K_n\) yields
\[
D_f(P_n\mid \mid Q_n)=D_f(PK_n\mid \mid QK_n)\le D_f(P\mid \mid Q)
\]
for every \(n\). This completes the proof.
\end{proof}

\begin{remark}
The convention that \(D_f(P\mid \mid Q)=+\infty\) for every \(P\not\ll Q\)
can invalidate the theorem when \(f_\infty<\infty\).
On \(\{0,1\}\), take \(f(t)=|t-1|\),
\(Q_n=(1-1/n)\delta_0+(1/n)\delta_1\), and \(P_n=P=\delta_1\).
Then \(D_f(P_n\mid \mid Q_n)=2(1-1/n)\), whereas under that convention the
limiting value at \(P\) would be \(D_f(\delta_1\|\delta_0)=+\infty\).
\end{remark}

\subsection{Some Properties about Weak Optimal Transport}
In this subsection, we present some properties of weak optimal transport.

\begin{lemma}\label{lem: l.s.c. of functional}
Assume that $c$ is non-negative and continuous. Let 
\[
    C\colon \mathbb{X} \times \mathcal{P}(\mathbb{U} \times \mathbb{V}) \owns (x, \xi) \longmapsto C(x,\xi):= C(\xi, \mathrm{Unif}_{x} ).
\]
Then
\begin{enumerate}
    \item $C$ is lower semicontinuous with respect to the product topology of
\[
    (\mathbb{X},d_\mathbb{X}) \times (\mathcal{P}(\mathbb{U} \times \mathbb{V}), W_p).
\]
    \item $C$ is bounded from below.
    \item
    For any fixed $x \in \mathbb{X}$, $C$ is convex i.e., for $\xi, \xi' \in \mathcal{P}(\mathbb{U} \times \mathbb{V})$ and $t \in [0,1]$,
\[
    C(t\xi + (1-t)\xi', \mathrm{Unif}_{x} )\leq t C(\xi , \mathrm{Unif}_{x} ) + (1-t) C(\xi', \mathrm{Unif}_{x} ).
\]
\end{enumerate}

\begin{proof}
Items 2 and 3 are straightforward: see \cite[Theorem 4.8]{villani2008optimal} for convexity of optimal transport. For item 1, we need to show the following: for any $d_\mathbb{X}(x_n,x) \rightarrow 0$ and $\xi_n \rightarrow \xi$ weakly as $n \rightarrow \infty$,
\[
   \liminf_{n\rightarrow \infty} C(\xi_n, \mathrm{Unif}_{x_n}( \cdot) ) \geq C(\xi, \mathrm{Unif}_{x} ).
\]
Since $c$ is non-negative and continuous, cost functional $(\mu, \nu) \mapsto C(\mu, \nu)$ is lower semicontinuous: see \cite[Lemma 4.3]{villani2008optimal}. Now, it suffices to show that $\mathrm{Unif}_{x_n} \rightarrow \mathrm{Unif}_{x}$ in weakly as $x_n \rightarrow x$, which is a consequence of \Cref{lem: weak convergence of uniform ansatz}.
\end{proof}
\end{lemma}

If $C$ satisfies \Cref{lem: l.s.c. of functional}, the corresponding weak optimal transport value is lower semicontiuous.

\begin{lemma}\cite[Theorem 3.2]{backhoff2022applications}\label{lem: l.s.c. of WOT}
Let $\mu \in \mathcal{P}(\mathbb{X})$ and $\nu \in \mathcal{P}(\mathbb{Y})$ such that $\nu$ has finite $p$-th moment for some $p > 1$. $\mathrm{WOT}_C(\mu, \nu)$ is lower semincontinuous for both $\mu$ and $\nu$ under weak topology.
\end{lemma}

\subsection{Shadow projection}
In this section, we characterize a solution for weak optimal transport projection \eqref{def: Bayes optimal transport minimization} if cost function is separable, i.e.,
\[
    c( (u_1, v_1), (u_2, v_2)) = c_{\mathbb{U}}(u_1, u_2) + c_\mathbb{V}(v_1, v_2).
\]
Such cost function includes the standard product $\ell^p$ metric for on Euclidean space.

Given any disintegration family $\{B_{\mathbb{V}}( \cdot \mid x) \}$ of $P_{\mathbb{V}}$ with respect to $P_{\mathbb{X}}$, of which existence is guaranteed by \Cref{Theorem:mult_dis}, for each $x \in \mathbb{X}$, let us focus on 
\begin{equation}\label{eq: Wasserstein projection on each fibre}
    \min_{(\rho_x)_{\mathbb{V}} = B_{\mathbb{V}}( \cdot \mid x)} C(\rho_x, \mathrm{Unif}_{x} ).
\end{equation}
This is similar to \eqref{def: optimal transport projection} without the pushforward constraint. Although multiple projections may exist, we will construct an explicit solution which was introduced by \citet{Eckstein_Nutz_2022} in which the authors call the \emph{shadow}.

\begin{lemma}\cite[Lemma 3.2]{Eckstein_Nutz_2022}\label{lem: shadow}
Let $(P_{\mathbb{U}},P_{\mathbb{V}}) \in \mathcal{P}(\mathbb{U}) \times \mathcal{P}(\mathbb{V})$ be given. Assume that $c: (\mathbb{U} \times \mathbb{V})^2 \rightarrow \mathbb{R}$ is the separable cost:
\[
    c( (u_1, v_1), (u_2, v_2)) = c_{\mathbb{U}}(u_1, u_2) + c_\mathbb{V}(v_1, v_2).
\]
For $\xi \in \mathcal{P}(\mathbb{U} \times \mathbb{V})$, consider
\[
    \inf_{\rho \in \Pi(P_{\mathbb{U}}, P_{\mathbb{V}})}C(\rho, \xi).
\]
Then, there is a solution and
\begin{align}\label{eq: Eckstein_Nutz}
	\min_{\rho \in \Pi(P_{\mathbb{U}}, P_{\mathbb{V}})}C(\rho, \xi) = C_{\mathbb{U}}(P_{\mathbb{U}}, \xi_{\mathbb{U}}) + C_\mathbb{V}(P_{\mathbb{V}}, \xi_\mathbb{V}) 
\end{align}    
where $\xi_{\bullet}$ denotes the marginal distribution of $\xi$.

Let $\pi_{\mathbb{U}}$ and $\pi_\mathbb{V}$ denote optimal couplings for $C_{\mathbb{U}}$ between $P_{\mathbb{U}}$ and $\xi_{\mathbb{U}}$, and $C_\mathbb{V}$ between $P_{\mathbb{V}}$ and $\xi_\mathbb{V}$, respectively. By the disintegration formula,
\[
    \pi_{\mathbb{U}}(\diff u_1, \diff u_2) = \kappa_{\mathbb{U}} (\diff u_2 \mid u_1) \xi_{\mathbb{U}}(\diff u_1), \quad \pi_{\mathbb{V}}(\diff v_1, \diff v_2) = \kappa_{\mathbb{V}} (\diff v_2 \mid v_1) \xi_{\mathbb{V}}(\diff v_1).
\]
The shadow of $\xi$ onto $\Pi(P_{\mathbb{U}}, P_{\mathbb{V}})$ is given as
\[
    \overline{\xi}(\diff u_2, \diff v_2) := \int_{\mathbb{U} \times \mathbb{V}} (\kappa_{\mathbb{U}} (\diff u_2 \mid u_1) \otimes \kappa_{\mathbb{V}} (\diff v_2 \mid v_1)) \xi(\diff u_1, \diff v_1),
\]
and it is a projection for \eqref{eq: Eckstein_Nutz}.
\end{lemma}

\begin{proposition}\label{prop: C_V projection}
Let $\pi_x$ denote an optimal coupling achieving $C_\mathbb{V}(B_{\mathbb{V}}( \cdot \mid x), (\mathrm{Unif}_{x})_{\mathbb{V}}(\cdot))$. By the disintegration formula, 
\[
    \pi_x(\diff v_1, \diff v_2) = \kappa_x(\diff v_2 \mid v_1) (\mathrm{Unif}_{x})_{\mathbb{V}}(\diff v_1).
\]
Define
\begin{equation}\label{eq: rho_x}
    \rho_x(\diff u, \diff v)  := \int_\mathbb{V} \kappa_x(\diff v \mid u) \mathrm{Unif}_{x}(\diff u, \diff u).
\end{equation}
Then, $\rho_x$ is a solution for \eqref{eq: Wasserstein projection on each fibre} and
\[
    \eqref{eq: Wasserstein projection on each fibre} = C_\mathbb{V}(B_{\mathbb{V}}( \cdot \mid x), (\mathrm{Unif}_{x})_{\mathbb{V}}(\cdot)).
\]

\begin{proof}
Using \Cref{lem: shadow}, \eqref{eq: Wasserstein projection on each fibre} can be written as
\begin{align*}
    \min_{\rho_{\mathbb{U}}(\cdot\mid x) \in \mathcal{P}(\mathbb{U})} \left\{ C_{\mathbb{U}}(\rho_{\mathbb{U}}(\cdot\mid x), \mathrm{Unif}_{g^{-1}\{x\}, \mathbb{U}}) + C_\mathbb{V}(B_{\mathbb{V}}( \cdot \mid x), (\mathrm{Unif}_{x})_{\mathbb{V}}(\cdot)) \right\}.
\end{align*}
Since $\rho_{\mathbb{U}}(\cdot\mid x)$ can be chosen freely to minimize the objective, it turns out that $\rho_{\mathbb{U}}=\mathrm{Unif}_{g^{-1}\{x\}, \mathbb{U}}$ is optimal. By \Cref{lem: shadow} again, $\rho_x$ defined in \eqref{eq: rho_x} is a solution for \eqref{eq: Wasserstein projection on each fibre}.

Also, leveraging \eqref{eq: Eckstein_Nutz}, it follows that
\[
    \eqref{eq: Wasserstein projection on each fibre} = C_\mathbb{V}(B_{\mathbb{V}}( \cdot \mid x), (\mathrm{Unif}_{x})_{\mathbb{V}}(\cdot)).
\]
This completes the proof.
\end{proof}
\end{proposition}

\subsection{Absolute Continuity}

The following proposition is stuided in \cite{MR3586941,Negro03032024}.
\begin{proposition}\label{prop:abs_cont_onlyif}
    If $\mu\ll\Leb^{s+t}$ with density $\rho$, then under the assumption that the Jacobian of $g := \mathbb{U}\times\mathbb{V}\rightarrow\mathbb{R}^k$ ($k \leq s+t$) is non-zero a.e. (or equivalently the Jacobian matrix is non-singular a.e.), $\mu\circ g^{-1}\ll \Leb^k$ with density given by
    \[\varrho(x) = \int_{g^{-1}\{x\}}\frac{\rho(u, v)}{\Jac g(u, v)}\Haus_{\mathbb{R}^{s+t}}^{s+t-k}(\diff(u, v)), ~x\in\mathbb{X}.\]
    Furthermore, for $\mu\circ g^{-1}$-a.e. $x$, the disintegration measure $\mu_{g^{-1}\{x\}}\ll \Haus_{\mathbb{R}^{s+t}}^{s+t-k}(\cdot\cap g^{-1}\{x\})$ with density given by
    \[\rho_{g^{-1}\{x\}}(u, v) = \frac{\rho(u, v)}{\varrho(x)\cdot \Jac g(u, v)}, ~u\in\mathbb{U}, v\in\mathbb{V}.\]
\end{proposition}

In particular, when $\mu = \Leb^{s+t}$, $\rho \equiv 1$ and
\begin{align*}
\varrho(x) &= \int_{g^{-1}\{x\}}\frac{1}{\Jac g(u, v)}\Haus_{\mathbb{R}^{s+t}}^{s+t-k}(\diff(u, v)), ~x\in\mathbb{X},\\
\rho_{g^{-1}\{x\}}(u, v) &= \frac{1}{\varrho(x)\cdot\Jac g(u, v)}, ~u\in\mathbb{U}, v\in\mathbb{V}.
\end{align*}
This gives us the following converse.
\begin{theorem}\label{Theorem:abs_cont_if}
Let $\mu\ll \Leb^k$, and consider any collection of probability measures $\{\mu_{g^{-1}\{x\}}\}_{x\in\mathbb{X}}$ with each $\mu_{g^{-1}\{x\}}$ concentrated on $g^{-1}\{x\}$ such that $\mu_{g^{-1}\{x\}}\ll \Haus^{s+t-k}_{\mathbb{R}^{s+t}}(\cdot\cap g^{-1}\{x\})$ except perhaps for a collection of $x$-s of $\Leb^k$-measure $0$. Then the measure $\mu := \int_{\mathbb{X}}\mu_{g^{-1}\{x\}}\mu(\diff x)$ over $\mathbb{U}\times\mathbb{V}$
    is absolutely continuous with respect to $\Leb^{s+t}$.
    \begin{proof}
        Let $N$ be a $\Leb^{s+t}$-null set. We then have
        \begin{align*}
            0 = \Leb^{s+t}(N)= \int_{\mathbb{X}}\int_{g^{-1}\{x\}\cap N}\frac{\Haus_{\mathbb{R}^n}^{s+t-k}(\diff(u, v))}{\varrho(x)\cdot\Jac g(u, v)}\varrho(x)\diff x = \int_{\mathbb{X}}\int_{g^{-1}\{x\}\cap N}\frac{\Haus_{\mathbb{R}^n}^{s+t-k}(\diff(u, v))}{\Jac g(u, v)}\diff x.
        \end{align*}
        This implies $\int_{g^{-1}\{x\}\cap N}\frac{\diff \Haus_{\mathbb{R}^{s+t}}^{s+t-k}}{\Jac g} = 0$ for a.a. $x$. Since $\Leb^{s+t}\big\{\Jac g > 0\big\}>0$, we have automatically $\Haus_{\mathbb{R}^{s+t}}^{s+t-k}\big\{\Jac g > 0\big\}>0$ by the isoperimetric inequality, which gives $\Haus_{\mathbb{R}^{s+t}}^{s+t-k}(g^{-1}\{x\}\cap N) = 0$ for a.a. $x$. Therefore, by assumption $\mu_{g^{-1}\{x\}}(N) = 0$ for a.a. $x$. Plugging this into the expression for $\mu$, we get
        \[\mu(N) = \int_{\mathbb{X}}\mu_{g^{-1}\{x\}}(N)\mu(\diff x) = 0\]
        as the problematic null-set of $x$-s where $\mu_{g^{-1}\{x\}}(N)\not=0$ is also a null set of $\mu$ by absolute continuity.
    \end{proof}
\end{theorem}

In particular, the above implies that $Q$ is absolutely continuous.

\begin{lemma}\label{lem: absolutely continuous Q}
    $Q\ll\gg \Leb^{s+t}$.
    \begin{proof}
    \Cref{Theorem:abs_cont_if} directly implies $Q\ll \Leb^{s+t}$ since $Q$ is integrated out of scaled Hausdorff measures on the $g$-contours.

    To see the opposite, fix $A\in\mathcal{\mathbb{U}\times\mathbb{V}}$.
    \begin{align*}
        Q(A) &:= \int_{\mathbb{X}}\int_{g^{-1}\{x\}\cap A}\frac{\Haus_{\mathbb{R}^{s+t}}^{s+t-k}(\diff u,\diff v)}{\Haus_{\mathbb{R}^{s+t}}^{s+t-k}(g^{-1}\{x\})}P_{\mathbb{X}}(x)\diff x\\
        &= \int_{\mathbb{X}}\int_{g^{-1}\{x\}}1_{A}(u, v)\frac{P_{\mathbb{X}}\circ g(u, v)}{\Haus_{\mathbb{R}^{s+t}}^{s+t-k}(g^{-1}\{g(u, v)\})}\Haus_{\mathbb{R}^{s+t}}^{s+t-k}(\diff u,\diff v)\diff x\\
        &= \int_{\mathbb{V}}\int_{\mathbb{U}}1_{A}(u, v)\frac{P_{\mathbb{X}}\circ g(u, v)}{\Haus_{\mathbb{R}^{s+t}}^{s+t-k}(g^{-1}\{g(u, v)\})}\Jac g(u, v)\diff u \diff v
    \end{align*}
    by the co-area formula. From this, we see that $Q$ has density $(u, v) \mapsto \frac{\Jac g(u, v)\cdot P_{\mathbb{X}}\circ g(u, v)}{\Haus_{\mathbb{R}^{s+t}}^{s+t-k}(g^{-1}\{g(u, v)\})}$. This is invertible so long as $P_{\mathbb{X}}$ has full support and $g$ has a non-singular Jacobian matrix.
    \end{proof}
\end{lemma}

\begin{corollary}\label{cor: P_V << Q_V}
If $P$ is absolutely continuous, then $P_{\mathbb{V}} \ll Q_\mathbb{V}$.
    \begin{proof}
        Let $N\in\mathcal{B}(\mathbb{V})$ with $Q_{\mathbb{V}}(N)\equiv 0$. Then
        \begin{align*}
            P_{\mathbb{V}}(N) &:= P(\mathbb{U}\times N) =  \int_{\mathbb{U}\times N}\frac{\diff P}{\diff Q}(u, v)Q(\diff u, \diff v) = 0.
        \end{align*}
Applying \Cref{lem: absolutely continuous Q}, the conclusion follows.
    \end{proof}
\end{corollary}

\section{Conclusion and future work}\label{sec: conclusion}
In this paper we studied the margin-constrained stochastic inverse problem. The
problem can be addressed by solving three projection problems over the set of
probability measures satisfying the marginal and pushforward constraints,
corresponding to the $f$-divergence, optimal transport and weak optimal
transport. We establish existence, uniqueness and a characterization of the
solutions, drawing on optimal transport and weak optimal transport arguments.
In particular, we prove that the solutions are consistent under mild
conditions, which provides a theoretical foundation for empirical study of the
problem.

One natural extension is to relax the noiseless-observation assumption. The
pushforward constraint $g_{\#}(\rho) = P_{\mathbb{X}}$ postulates noise-free
observations, an assumption often violated in practice. A more realistic model
would be
\[
  X = g(U,V) + Z, \qquad (U,V) \sim \rho,
\]
with $Z$ an unknown noise term---a nonlinear regression model with additive
noise, of the kind studied in statistics and machine learning. Since noise is
generally present, the inverse problem must account for it, which makes the
problem both more realistic and more challenging. We leave the
margin-constrained stochastic inverse problem with noisy observations for
future work.

\section*{Acknowledgement}
A part of this work was done when SB was at Simon Fraser University, and JK was at University of British Columbia and PIMS. JK and SB appreciate their support and hospitality. JK is supported by CUHK-SZ start-up UDF03004229.

\section*{AI use}
Some proofs in this paper were developed with assistance from ChatGPT (OpenAI) on the human authors' guidance based on the human-generated idea. The human authors checked and reorganized AI-generated proofs. The authors assume responsibility for all contents.

\bibliographystyle{plainnat}
\bibliography{reference}

\end{document}